\makeatletter
\AddToHookNext{cmd/maketitle/before}{%
  \ifdefined\cref@old@label@in@display
    \ifx\ltx@label\label
      \def\label@in@display@noarg#1{\cref@old@label@in@display{#1}}%
    \fi
  \fi}
\makeatother
\documentclass[onefignum,onetabnum]{siamart251216}

\usepackage[T1]{fontenc}
\usepackage[utf8]{inputenc}
\usepackage{amsfonts,amssymb,bm,mathtools}
\usepackage{booktabs}
\usepackage{graphicx}
\usepackage{epstopdf}
\usepackage{placeins}
\usepackage{ntheorem}
\usepackage{needspace}
\usepackage{tikz}
\tikzset{dash dot/.style={dashdotted}}
\DeclareGraphicsExtensions{.pdf,.png,.jpg,.eps}
\hypersetup{hidelinks,
  pdftitle={Energy-dissipative parametric local discontinuous Galerkin methods for mean curvature flow},
  pdfauthor={Xiuhui Guo, Wei Jiang, Aozhou Li, and Chunmei Su}}
\definecolor{curveone}{rgb}{0,0.447,0.741}
\definecolor{curvetwo}{rgb}{0.850,0.325,0.098}
\definecolor{curvethree}{rgb}{0.494,0.184,0.556}
\definecolor{curvefour}{rgb}{0.466,0.674,0.188}
\newcommand{\rev}[1]{#1}
\newcommand{\dd}{\mathrm d}
\newcommand{\R}{\mathbb R}
\newcommand{\hK}{\widehat K}
\newcommand{\he}{\widehat e}
\newcommand{\hx}{\widehat{\bm x}}
\newcommand{\Dhat}{D_{\widehat{\bm x}}}
\newcommand{\Divhat}{\operatorname{Div}_{\widehat{\boldsymbol{x}}}}
\newcommand{\Jump}[1]{[\![#1]\!]}
\newcommand{\Avg}[1]{\{\!\{#1\}\!\}}
\newcommand{\Pk}[1]{\mathbb{P}^{#1}}
\newcommand{\bX}{\bm{X}}
\newcommand{\bn}{\bm{n}}
\newcommand{\bzeta}{\bm{\zeta}}

\newsavebox{\diagnosticbox}
\newlength{\diagnosticwidth}
\newlength{\diagnosticheight}
\newcommand{\compactdiagnosticrows}[3]{%
  \begingroup
  \sbox{\diagnosticbox}{#3\unskip}%
  \setlength{\diagnosticwidth}{\wd\diagnosticbox}%
  \setlength{\diagnosticheight}{\ht\diagnosticbox}%
  \addtolength{\diagnosticheight}{\dp\diagnosticbox}%
  \begin{tikzpicture}[x=\diagnosticwidth,y=\diagnosticheight]
    \begin{scope}
      \clip (0,0) rectangle (1,#1);
      \node[anchor=south west,inner sep=0pt,outer sep=0pt]
        at (0,0) {\usebox{\diagnosticbox}};
    \end{scope}
    \begin{scope}
      \clip (0,#1) rectangle (1,{1+#1-#2});
      \node[anchor=south west,inner sep=0pt,outer sep=0pt]
        at (0,{#1-#2}) {\usebox{\diagnosticbox}};
    \end{scope}
    \pgfresetboundingbox
    \path[use as bounding box] (0,0) rectangle (1,{1+#1-#2});
  \end{tikzpicture}%
  \endgroup
}

\newsiamremark{remark}{Remark}

\headers{Parametric LDG methods for mean curvature flow}{X. Guo, W. Jiang, A. Li, and C. Su}
\title{Energy-dissipative parametric local discontinuous Galerkin methods for mean curvature flow%
\thanks{\textbf{Funding.} Wei Jiang is supported by the National Natural
Science Foundation of China (grants 12671530 and 12271414). Chunmei Su is
supported by the National Key R\&D Program of China (grant 2023YFA1008902)
and the National Natural Science Foundation of China (grant 12522118).}}
\author{
Xiuhui Guo\thanks{QiuZhen College, Tsinghua University, Beijing 100084, China
  (\email{gxh23@mails.tsinghua.edu.cn}).}
\and Wei Jiang\thanks{School of Mathematics and Statistics, Hubei Key Laboratory of Computational Science, Wuhan University, Wuhan 430072, China (\email{jiangwei1007@whu.edu.cn}).}
\and Aozhou Li\thanks{School of Mathematics and Statistics, Wuhan University, Wuhan 430072, China (\email{lee\_aozhou@whu.edu.cn}).}
\and Chunmei Su\thanks{Yau Mathematical Sciences Center, Tsinghua University, Beijing 100084; and Beijing Institute of Mathematical Sciences and Applications, Beijing 101408, China
  (\email{sucm@tsinghua.edu.cn}).}
}

\begin{document}
\maketitle

\begin{abstract}
We develop and analyze a parametric local discontinuous Galerkin (LDG) method of arbitrary polynomial degree for mean curvature flow of closed surfaces in \(\R^3\). Discontinuous polynomial patches on a fixed polyhedral reference triangulation are coupled across edges by conservative numerical fluxes rescaled to account for unequal reference edge lengths. Under the stated admissibility assumptions, we establish a semidiscrete energy dissipation law and an exact fully discrete energy balance for a modified energy combining the area induced by the auxiliary gradient with a jump penalty on the surface position. The resulting linearly implicit backward Euler scheme requires a single global linear solve per step and is solvable for every positive time step from any admissible previous state. We characterize uniqueness completely and, under the corresponding conditions, reduce the coupled system via element-local curvature elimination to a sparse symmetric positive definite Schur-complement system. We also identify compatible Gaussian quadrature rules that preserve both the energy balance and the reduction. Shrinking-sphere experiments exhibit sampled radial-error convergence rates of approximately \(k+1\) for polynomial degrees \(k=1,2,3\) under simultaneous space--time refinement, while dumbbell and torus benchmarks compare mesh quality against conforming methods and show that global energy decay can coexist with trace separation and severe local mesh deterioration.
\end{abstract}

\begin{keywords}
mean curvature flow, local discontinuous Galerkin method, parametric surface approximation, energy dissipation, mesh quality
\end{keywords}
\begin{MSCcodes}
65M60, 65M12, 53E10
\end{MSCcodes}

\section{Introduction}\label{sec:introduction}
Mean curvature flow (MCF) is the \(L^2\)-gradient flow of surface area; for a smooth closed surface, the rate of area decrease equals the integral of the squared mean curvature \cite{BarrettGarckeNurnberg2020,DeckelnickDziukElliott2005}. Over the past several decades, a wide variety of numerical methods have been developed for approximating MCF. Implicit techniques such as level-set and phase-field methods capture the interface indirectly and accommodate topological changes naturally \cite{BonnetierBretinMasnou2023,FischerMarveggio2023,OsherSethian1988}. By contrast, direct methods such as finite difference and finite element methods track the surface through an evolving mesh, providing sharp interface resolution and high geometric accuracy prior to singularity formation. Designing discretizations that preserve the energy-dissipation structure while maintaining good mesh quality remains a central challenge for MCF and geometric flows more broadly.

The parametric finite element method (PFEM) introduced by Dziuk \cite{Dziuk1990} evolves the surface position via the Laplace--Beltrami representation of the mean curvature vector. The variational formulations of Barrett, Garcke, and N\"urnberg (BGN) induce tangential node motion that combines energy stability with favorable mesh redistribution \cite{BarrettGarckeNurnberg2008,BarrettGarckeNurnberg2020}. Complementary strategies for controlling mesh distortion include the DeTurck trick \cite{ElliottFritz2017}, artificial tangential velocities \cite{DuanLi2024,HuLi2022}, and schemes derived from modified harmonic map heat flow \cite{Duan2024MeshPreserving}. Recently, Gao et al.\ \cite{GaoGarckeLiTang2025} combined the energy stability of the BGN formulation with a minimal deformation rate principle to improve mesh quality.

Rigorous convergence analyses have also been established for several MCF discretizations. Kov\'acs, Li, and Lubich \cite{KovacsLiLubich2019} proved optimal-order error estimates for a coupled evolving-surface formulation approximating position, normal vector, and mean curvature. For Dziuk's original formulation, convergence of the semidiscrete scheme was established for sufficiently high polynomial degrees \cite{Li2021,BaiLiErratum2023}. Bai and Li \cite{BaiLi2024} introduced a projected-distance framework and proved convergence of the fully discrete scheme for polynomial degrees \(k\ge3\) under appropriate regularity and discretization assumptions; Huang, Li, and Tang \cite{HuangLiTang2026} subsequently applied this framework to analyze a fully discrete method with minimal deformation rate tangential motion.

High-order approximation and discrete energy stability have likewise been combined in conforming PFEMs. Garcke et al.\ \cite{GarckeNurnbergPraetoriusZhang2025} extended the BGN formulation to high-order isoparametric finite elements and proved discrete dissipation of the geometric surface area for MCF. Toward higher-order temporal accuracy, Jiang, Su, and Zhang \cite{JiangSuZhang2024} constructed BGN-based backward differentiation formula schemes. Zhang, Andrews, and Farrell \cite{ZhangAndrewsFarrell2026} employed auxiliary variables with continuous Petrov--Galerkin time stepping to achieve arbitrary-order space--time schemes that dissipate area and, for surface diffusion, conserve volume. Using local pullback flow maps and Runge--Kutta collocation, Bao, Li, and Wang \cite{BaoLiWang2026} developed arbitrarily high-order structure-preserving PFEMs for surface diffusion and volume-preserving MCF.

The local discontinuous Galerkin (LDG) framework of Cockburn and Shu \cite{CockburnShu1998} offers an alternative avenue for high-order discretization based on discontinuous polynomial spaces, auxiliary variables, and numerical fluxes. Xu and Shu \cite{XuShu2009} introduced LDG methods for surface diffusion and Willmore flow of graphs, followed by optimal error estimates on Cartesian meshes due to Ji and Xu \cite{JiXu2011,JiXu2012}. Guo and Filbet \cite{GuoFilbet2018} coupled LDG discretization with a level-set formulation for Willmore flow. For PDEs posed on prescribed surfaces, related contributions include high-order DG methods for elliptic problems \cite{AntoniettiDednerMadhavanStangalinoStinnerVerani2015} and LDG schemes for convection--diffusion and Cahn--Hilliard equations \cite{XuXu2024}. In the parametric setting, Guo, Jiang, and Su \cite{GuoJiangSu2026} recently developed high-order parametric LDG methods for anisotropic curve-shortening flows.

In this work, we extend the parametric LDG approach from planar curves to MCF of closed surfaces in \(\R^3\). The evolving surface is represented by discontinuous polynomial patches of arbitrary degree \(k\ge1\) on a fixed polyhedral reference triangulation, permitting element-local mass matrices and local recovery of auxiliary variables while coupling neighboring patches through numerical fluxes. Extending the formulation to two-dimensional surfaces introduces two structural issues. First, the two copies of a shared edge in local reference coordinates generally have different Euclidean lengths; the conormal fluxes and jump penalties must account for these edge measures to ensure flux conservation and discrete adjointness. Second, the lifted auxiliary gradient in the LDG flux incorporates jumps between neighboring traces and therefore differs, in general, from the elementwise derivative of the position map governing geometric patch area. Consequently, the discrete energy dissipated by the scheme must reflect this distinction.

Our formulation resolves both issues through edge-rescaled conservative fluxes and a modified surface energy. The main contributions of this paper are as follows:
\begin{enumerate}
\item \emph{Conservative fluxes and semidiscrete energy dissipation.}
We rescale the numerical fluxes and jump penalties by the reference edge lengths to achieve conservative coupling and a discrete integration-by-parts identity (Lemma~\ref{lem:discrete-adjoint}). For differentiable solutions with a full-rank auxiliary gradient, this yields dissipation of a modified energy combining the area induced by the auxiliary gradient with a penalty on position jumps (Theorem~\ref{thm:semidiscrete-energy}).

\item \emph{A linearly implicit scheme with an exact energy balance.}
Freezing the geometric coefficients at the previous time level yields a backward Euler scheme requiring only one global linear solve per step. Under the admissibility condition \eqref{eq:coefficient-assumption}, every solution satisfies an exact discrete energy balance for arbitrary positive time steps (Theorem~\ref{thm:energy-dissipation}).

\item \emph{Solvability, uniqueness, and efficient implementation.}
For each admissible previous state, we prove solvability for every positive time step and establish necessary and sufficient conditions for uniqueness (Theorem~\ref{thm:well-posedness} and Corollary~\ref{cor:normal-moments}), showing in particular that uniqueness holds for any embedded closed Lipschitz surface enclosing positive volume (Corollary~\ref{cor:closed-surface-normals}). Under these conditions, local curvature elimination reduces the scheme to a sparse symmetric positive definite Schur-complement system (Proposition~\ref{prop:schur-complement}). We further identify positive-weight quadrature rules that preserve both the energy balance and this reduction (Proposition~\ref{prop:quadrature-balance}).

\item \emph{Numerical accuracy and geometric diagnostics.}
Shrinking-sphere experiments demonstrate sampled radial-error convergence rates of approximately \(k+1\) for \(k=1,2,3\) under simultaneous mesh and time-step refinement. Dumbbell experiments compare geometric evolution and mesh quality against conforming methods; together with torus benchmarks, they illustrate that global energy decay and a small energy--area discrepancy can coexist with trace separation and severe local mesh deterioration.
\end{enumerate}

The remainder of the paper is organized as follows. Section~\ref{sec:geometry} presents the geometric formulation of MCF in local coordinates. Section~\ref{sec:ldg} introduces the spatial LDG discretization and proves the semidiscrete energy law. Section~\ref{sec:fully-discrete} develops the time discretization and analyzes energy dissipation, solvability, uniqueness, Schur-complement reduction, and quadrature preservation. Numerical experiments are reported in Section~\ref{sec:experiments}, and Section~\ref{sec:conclusion} concludes the paper.

\section{Geometric formulation}\label{sec:geometry}
Let \(\bX(\cdot,t)\) parametrize a smooth, closed, oriented surface \(\Gamma(t)\subset\R^3\) with outward unit normal \(\bn\). We adopt the convention that the mean curvature \(H\) is the sum of the principal curvatures, so that \(H>0\) on a sphere equipped with its outward normal. The normal velocity \(V_n=\partial_t\bX\cdot\bn\) and mean curvature then satisfy
\begin{equation}\label{eq:mcf-model}
 V_n=-H,\qquad H\bn=-\Delta_\Gamma\bX,
\end{equation}
where \(\Delta_\Gamma\) is the surface Laplace--Beltrami operator. Tangential motion alters the parametrization without changing the total surface area, since the surface divergence of a tangential vector field integrates to zero on a closed surface. Using \(\operatorname{div}_\Gamma\bn=H\) and \(V_n=-H\), we obtain the classical area-dissipation identity \cite{DeckelnickDziukElliott2005,DziukElliott2013}
\begin{equation}\label{eq:continuous-area}
 \frac{\dd}{\dd t}|\Gamma(t)|
 =\int_{\Gamma(t)}H V_n\,\dd S=-\int_{\Gamma(t)}H^2\,\dd S.
\end{equation}

For \(q=(\bm q_1,\bm q_2)\in\R^{3\times2}\), define
\[
 G(q)=q^Tq,\quad \bn^\star(q)=\bm q_1\times\bm q_2,\quad
 g(q)=|\bn^\star(q)|=\sqrt{\det G(q)},\quad \bn(q)=\bn^\star(q)/g(q).
\]
The function \(g\) is defined for every \(q\in\R^{3\times2}\) and is smooth on the open set of rank-two matrices. We denote by \(Dg(q)\) its matrix gradient with respect to the Frobenius inner product \(P:R=\operatorname{tr}(P^TR)\), characterized by
\[
 \left.\frac{\dd}{\dd\varepsilon}g(q+\varepsilon r)\right|_{\varepsilon=0}
 =Dg(q):r,\qquad \forall\,r=(\bm r_1,\bm r_2)\in\R^{3\times2}.
\]
Whenever \(\operatorname{rank}q=2\), the metric matrix \(G(q)\) is symmetric positive definite. Since \(\left.\frac{\dd}{\dd\varepsilon}G(q+\varepsilon r)\right|_{\varepsilon=0}=r^Tq+q^Tr\), Jacobi's formula and the symmetry of \(G(q)^{-1}\) yield
\[
 \left.\frac{\dd}{\dd\varepsilon}g(q+\varepsilon r)\right|_{\varepsilon=0}
 =\frac{g(q)}{2}\operatorname{tr}\bigl(G(q)^{-1}(r^Tq+q^Tr)\bigr)
 =\bigl(g(q)qG(q)^{-1}\bigr):r,
\]
and hence \(Dg(q)=g(q)qG(q)^{-1}\). Alternatively, differentiating the cross-product definition of \(g\) gives
\[
 Dg(q):r
 =\bn(q)\cdot(\bm r_1\times\bm q_2+\bm q_1\times\bm r_2)
 =(\bm q_2\times\bn(q))\cdot\bm r_1+(\bn(q)\times\bm q_1)\cdot\bm r_2,
\]
so that \(Dg(q)=(\bm q_2\times\bn(q),\,\bn(q)\times\bm q_1)\). Because \(\bm q_1\) and \(\bm q_2\) are orthogonal to \(\bn(q)\), this representation also implies \(|Dg(q)|_F^2=|\bm q_1|^2+|\bm q_2|^2=|q|_F^2\).

In oriented local coordinates \(\bzeta=(\zeta_1,\zeta_2)^T\), let \(Q=D_{\bzeta}\bX=(\bm Q_1,\bm Q_2)\in\R^{3\times2}\) denote the Jacobian matrix of the parametrization, whose columns span the tangent plane. The first fundamental form is represented by \(G=G(Q)\in\R^{2\times2}\), and the area-weighted normal is \(\bn^\star=\bn^\star(Q)\). Wherever \(\bX\) is a regular immersion (\(\operatorname{rank}Q=2\)), the area density, unit normal, and surface measure take the forms \(g=g(Q)=|\bn^\star|>0\), \(\bn=\bn^\star/g\), and \(\dd S=g\,\dd\bzeta\), respectively.

In these coordinates, the Laplace--Beltrami operator reads \cite[Section~2.1]{DziukElliott2013}
\[
 \Delta_\Gamma\bX=g^{-1}\operatorname{Div}_{\bzeta}(gQG^{-1}),
 \qquad
 \operatorname{Div}_{\bzeta}P=\partial_{\zeta_1}\bm P_1+\partial_{\zeta_2}\bm P_2
 \quad\text{for }P=(\bm P_1,\bm P_2).
\]
Multiplying \eqref{eq:mcf-model} by \(g\), we obtain the local divergence-form system
\begin{equation}\label{eq:local-coordinate-system}
 \bn^\star\cdot\partial_t\bX+Hg=0,\qquad
 H\bn^\star+\operatorname{Div}_{\bzeta}(gQG^{-1})=0.
\end{equation}
At the continuous level, the area-weighted normal, area density, and flux are all determined by the same Jacobian \(Q\). In our parametric LDG discretization, the area-weighted normal and geometric area density are computed from the elementwise derivative of the position map, whereas the flux \(Dg(Q)=g(Q)QG(Q)^{-1}\) is approximated via an auxiliary gradient incorporating inter-element trace coupling.

\section{Spatial LDG formulation}\label{sec:ldg}
We formulate a parametric LDG method on a fixed polyhedral reference surface using discontinuous polynomial patches, an auxiliary gradient variable, and numerical fluxes expressed in a common edge parameter. We establish flux conservation, consistency with smooth regular parametrizations, and a discrete adjointness identity, leading to a semidiscrete energy dissipation law under the stated rank condition. All integrals in this section are evaluated exactly; quadrature conditions are treated in Section~\ref{sec:fully-discrete}.

\subsection{Reference mesh and discrete spaces}
Let \(\Gamma_h\subset\R^3\) be a fixed, closed, oriented polyhedral surface equipped with a conforming triangulation \(\mathcal T_h\) consisting of finitely many connected components. Because \(\Gamma_h\) has no boundary, every edge is shared by exactly two triangles. Let \(N\) denote the number of triangles and set \(h=\max_{K\in\mathcal T_h}\operatorname{diam}(K)\). Each triangle \(K\in\mathcal T_h\) is the image of the canonical reference triangle
\[
 \hK=\{\hx=(\widehat{x}_1,\widehat{x}_2)\in\R^2:
       \widehat{x}_1\ge0,\ \widehat{x}_2\ge0,\ \widehat{x}_1+\widehat{x}_2\le1\}
\]
under a fixed orientation-preserving affine map \(\Phi_K:\hK\to K\). For any field \(v\) on \(\Gamma_h\), write \(v_K=(v|_K)\circ\Phi_K\) for its local pullback, and for a vector-valued field \(\bm v\), let \(\Dhat\bm v_K=(\partial_{\widehat{x}_1}\bm v_K,\partial_{\widehat{x}_2}\bm v_K)\) denote differentiation in the reference coordinates on \(\hK\).

For \(k\ge1\), define the broken scalar polynomial space
\[
 V_h^k=\{v\in L^2(\Gamma_h):v_K\in\Pk{k}(\hK)\text{ for every }K\in\mathcal T_h\},
\]
where \(\Pk{k}(\hK)\) is the space of polynomials of total degree at most \(k\), with dimension \(n_k=(k+1)(k+2)/2\). Set \(W_h^k=[V_h^k]^3\) and \(\Sigma_h^k=[V_h^k]^{3\times2}\). Functions in these spaces carry independent traces on neighboring elements, and the two columns of a matrix field in \(\Sigma_h^k\) correspond to the local reference coordinates \(\hx\) of that element.

A discrete position \(\bX_h(t)\in W_h^k\) defines the physical patch \(\sigma_K(t)=\bX_{h,K}(\hK,t)\) on each \(K\in\mathcal T_h\). The elementwise geometric derivative, area-weighted normal, and area density are
\[
 Q_{h,K}=\Dhat\bX_{h,K},\qquad
 \bn_{h,K}^\star=\bn^\star(Q_{h,K})
   =(\bX_{h,K})_{\widehat{x}_1}\times(\bX_{h,K})_{\widehat{x}_2},\qquad
 w_{h,K}=|\bn_{h,K}^\star|.
\]
Wherever \(Q_{h,K}\) has rank two, \(\sigma_K(t)\) is a regular immersion with induced unit normal \(\bn_{h,K}=\bn_{h,K}^\star/w_{h,K}\). The geometric area of the indexed patches is
\begin{equation}\label{eq:geometric-area}
 S(t)=\sum_{K\in\mathcal T_h}\int_{\hK}|\bn_{h,K}^\star|\,\dd\hx
     =\sum_{K\in\mathcal T_h}\int_{\hK}w_{h,K}\,\dd\hx,
\end{equation}
which counts overlapping images according to parametrization multiplicity and does not require the discontinuous patches to form an embedded closed surface.

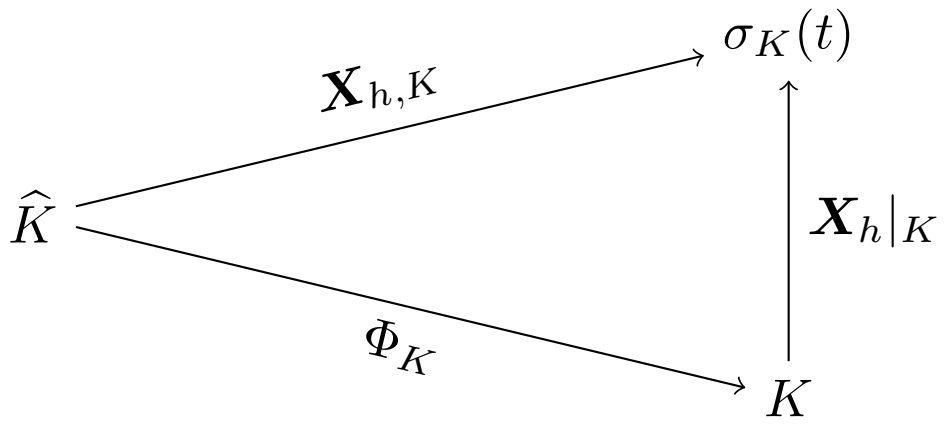
\begin{figure}[!htbp]
\centering
\begin{tikzpicture}[x=1cm,y=1cm]
 \node (ref) at (0,0) {$\hK$};
 \node (physical) at (5,1.2) {$\sigma_K(t)$};
 \node (parameter) at (5,-1.2) {$K$};
 \draw[->] (ref) -- node[above,sloped] {$\bX_{h,K}$} (physical);
 \draw[->] (ref) -- node[below,sloped] {$\Phi_K$} (parameter);
 \draw[->] (parameter) -- node[right] {$\bX_h|_{K}$} (physical);
\end{tikzpicture}
\caption{The canonical reference triangle \(\hK\), parameter element \(K\), and physical patch \(\sigma_K\).}
\label{fig:reference-parametric-physical-map}
\end{figure}

The reference-to-physical mapping is illustrated in Figure~\ref{fig:reference-parametric-physical-map}. While the same elementwise pullback underlies conforming isoparametric PFEMs \cite[Section~3.1]{GarckeNurnbergPraetoriusZhang2025}, the present formulation allows neighboring position traces to separate.

Given a continuous, elementwise smooth parametrization \(\bX^0:\Gamma_h\to\Gamma(0)\) of the initial surface, we define the initial discrete position by nodal Lagrange interpolation,
\begin{equation}\label{eq:initial-position-interpolation}
 \bX_h^0=I_h^k\bX^0,\qquad
 \bX_{h,K}^0(\widehat{\bm a}_i)=\bX^0(\Phi_K(\widehat{\bm a}_i)),
\end{equation}
where \(\widehat{\bm a}_i\) are the standard degree-\(k\) Lagrange nodes chosen consistently on shared edges. Neighboring polynomial traces therefore agree at \(k+1\) distinct points along each edge and hence coincide identically across every edge.

\subsection{Auxiliary variables and edge-rescaled numerical fluxes}\label{sec32}
On each reference triangle \(K\), suppressing the element subscript, write \(\bn_{\bX}^\star=\bX_{\widehat{x}_1}\times\bX_{\widehat{x}_2}\) and \(g_{\bX}=|\bn_{\bX}^\star|\). For a regular parametrization, \eqref{eq:local-coordinate-system} can be written as the first-order system
\begin{equation}\label{eq:first-order-system}
 \begin{aligned}
  \bn_{\bX}^\star\cdot\partial_t\bX+Hg_{\bX}&=0,&
  H\bn_{\bX}^\star+\Divhat p&=0,\\
  p&=g(q)qG(q)^{-1},&
  q&=\Dhat\bX.
 \end{aligned}
\end{equation}
Here \(q\) is the geometric Jacobian and \(p\) is the associated area-gradient flux. At the discrete level, \(q_h\) lives in a separate polynomial space and incorporates contributions from neighboring position traces.

Let \(\mathcal E_h\) denote the set of edges of \(\mathcal T_h\). For each edge \(e\in\mathcal E_h\), fix an ordering \((K,E)\) of its two adjacent triangles, with reference preimages \(\he_K=\Phi_K^{-1}(e)\) and \(\he_E=\Phi_E^{-1}(e)\) of Euclidean lengths \(\ell_{e,K}\) and \(\ell_{e,E}\), respectively. Note that these lengths need not coincide, since an edge of \(\hK\) has length \(1\) or \(\sqrt{2}\). Choose affine parametrizations \(\rho_{e,K},\rho_{e,E}:[0,1]\to\hK\) such that \(\Phi_K\circ\rho_{e,K}=\Phi_E\circ\rho_{e,E}\); a common parameter \(s\in[0,1]\) then identifies corresponding points along \(e\), with reference arc-length elements \(\dd\widehat s_K=\ell_{e,K}\,\dd s\) and \(\dd\widehat s_E=\ell_{e,E}\,\dd s\). In edge integrals we abbreviate \(v_K\circ\rho_{e,K}\) and \(v_E\circ\rho_{e,E}\) by \(v_K\) and \(v_E\), and define the jump and average
\[
 \Jump{v}_K=v_E-v_K=-\Jump{v}_E,\qquad
 \Avg{v}=\tfrac12(v_K+v_E).
\]

Let \(\bm\nu_K\in\R^2\) denote the outward unit normal along \(\partial\hK\). For each edge \(e\in\mathcal E_h\), prescribe a finite, time-independent penalty parameter \(\gamma_e\ge0\) and define the edge-rescaled weight
\begin{equation}\label{eq:penalty-compatibility}
 \omega_{e,K}=\gamma_e/\ell_{e,K},\qquad
 \omega_{e,K}\,\dd\widehat s_K=\omega_{e,E}\,\dd\widehat s_E=\gamma_e\,\dd s,
\end{equation}
compensating for unequal reference arc-length measures on the two copies of \(e\). For \(\bX_h\in W_h^k\) and \(p_h\in\Sigma_h^k\), define the position and conormal numerical fluxes by
\begin{equation}\label{eq:numerical-fluxes}
 \widehat\bX_h=\Avg{\bX_h},\qquad
 \widehat{p_h\bm\nu_K}
 =\frac12\left(p_{h,K}\bm\nu_K-\frac{\ell_{e,E}}{\ell_{e,K}}p_{h,E}\bm\nu_E\right)
  +\omega_{e,K}\Jump{\bX_h}_K.
\end{equation}
Introducing the central flux density with respect to the common parameter \(s\),
\[
 F_e(p_h)=\tfrac12\bigl(\ell_{e,K}p_{h,K}\bm\nu_K-\ell_{e,E}p_{h,E}\bm\nu_E\bigr),
\]
we see that the scaled outward numerical flux densities satisfy exact conservation:
\begin{equation}\label{eq:paired-flux}
 \ell_{e,K}\widehat{p_h\bm\nu_K}
 =F_e(p_h)+\gamma_e\Jump{\bX_h}_K
 =-\ell_{e,E}\widehat{p_h\bm\nu_E}.
\end{equation}
Swapping the ordering \((K,E)\) reverses the signs of both \(F_e(p_h)\) and \(\Jump{\bX_h}_K\), leaving the assembled formulation independent of edge orientation.

To verify consistency, let \(\bX:\Gamma_h\to\Gamma\) be a continuous, elementwise smooth parametrization of a smooth regular surface \(\Gamma\) with rank-two local Jacobians and unit normals \(\bn\) matching across every edge. Set \(q_K=\Dhat\bX_K\) and \(p_K=Dg(q_K)=g(q_K)q_KG(q_K)^{-1}\). For \(\bm\nu_K=(\nu_1,\nu_2)^T\), let \(\widehat{\bm t}_K=(-\nu_2,\nu_1)^T\) be the positively oriented unit tangent along \(\partial\hK\). The cross-product formula for \(Dg\) gives
\[
 p_K\bm\nu_K
 =\nu_1(\bm q_{K,2}\times\bn)+\nu_2(\bn\times\bm q_{K,1})
 =(\nu_1\bm q_{K,2}-\nu_2\bm q_{K,1})\times\bn
 =(q_K\widehat{\bm t}_K)\times\bn.
\]
Because consistently oriented adjacent triangles traverse their shared edge in opposite directions, there exists \(\varepsilon_e\in\{-1,1\}\) such that \(\rho_{e,K}'=\varepsilon_e\ell_{e,K}\widehat{\bm t}_K\) and \(\rho_{e,E}'=-\varepsilon_e\ell_{e,E}\widehat{\bm t}_E\). Differentiating the matching trace identity \(\bX_K\circ\rho_{e,K}=\bX_E\circ\rho_{e,E}\) yields \(\ell_{e,K}q_K\widehat{\bm t}_K+\ell_{e,E}q_E\widehat{\bm t}_E=\bm0\). Taking the cross product with the common unit normal \(\bn\) gives \(\ell_{e,K}p_K\bm\nu_K+\ell_{e,E}p_E\bm\nu_E=\bm0\). Since \(\Jump{\bX}_K=\bm0\), substituting into \eqref{eq:numerical-fluxes} yields \(\widehat\bX=\bX\) and \(\widehat{p\bm\nu_K}=p_K\bm\nu_K\), establishing consistency with the smooth conormal flux.

For local pullbacks, let \((\cdot,\cdot)_K\) denote the unweighted \(L^2(\hK)\) inner product (with scalar, Euclidean, or Frobenius contraction as appropriate), let \(\langle\cdot,\cdot\rangle_{\partial\hK}\) denote the unweighted \(L^2(\partial\hK)\) inner product with respect to reference arc length \(\dd\widehat s_K\), and set \((\cdot,\cdot)_h=\sum_{K\in\mathcal T_h}(\cdot,\cdot)_K\). Geometric area factors appear explicitly wherever required.

Given \(\bX_h^0\in W_h^k\), the semidiscrete parametric LDG method seeks \(\bX_h(t)\in W_h^k\), \(H_h(t)\in V_h^k\), and \(q_h(t),p_h(t)\in\Sigma_h^k\) with \(\bX_h(0)=\bX_h^0\) such that, on each element \(K\in\mathcal T_h\),
\begin{subequations}\label{eq:semidiscrete-scheme}
\begin{align}
 (\bn_h^\star\cdot\partial_t\bX_h,\phi)_K+(H_h w_h,\phi)_K&=0,\label{eq:semidiscrete-normal}\\
 (H_h\bn_h^\star,\bm\psi)_K-(p_h,\Dhat\bm\psi)_K
   +\langle\widehat{p_h\bm\nu_K},\bm\psi\rangle_{\partial\hK}&=0,\label{eq:semidiscrete-curvature}\\
 (p_h,\Theta)_K-(Dg(q_h),\Theta)_K&=0,\label{eq:semidiscrete-metric}\\
 (q_h,\vartheta)_K+(\bX_h,\Divhat\vartheta)_K
   -\langle\widehat\bX_h,\vartheta\bm\nu_K\rangle_{\partial\hK}&=0,\label{eq:semidiscrete-gradient}
\end{align}
\end{subequations}
for all \(\phi\in\Pk{k}(\hK)\), \(\bm\psi\in[\Pk{k}(\hK)]^3\), and \(\Theta,\vartheta\in[\Pk{k}(\hK)]^{3\times2}\), where \(\bn_h^\star=\bn^\star(\Dhat\bX_h)\) and \(w_h=|\bn_h^\star|\) (with element subscripts suppressed). Whenever \(q_h\) has rank two almost everywhere on each element, \(|Dg(q_h)|_F=|q_h|_F\) implies \(Dg(q_h)\in L^2(\hK)^{3\times2}\), so \eqref{eq:semidiscrete-metric} uniquely determines \(p_h\) elementwise as the \(L^2(\hK)\)-orthogonal projection of \(Dg(q_h)\) onto \([\Pk{k}(\hK)]^{3\times2}\).

\subsection{Discrete gradient and semidiscrete energy law}
Define the discrete gradient operator \(\mathcal G_h:W_h^k\to\Sigma_h^k\) elementwise by
\begin{equation}\label{eq:discrete-gradient}
 (\mathcal G_h\bm v,\vartheta)_K
 =-(\bm v,\Divhat\vartheta)_K
 +\int_{\partial\hK}\Avg{\bm v}\cdot(\vartheta\bm\nu_K)\,\dd\widehat s_K,
 \qquad \forall\,\vartheta\in[\Pk{k}(\hK)]^{3\times2}.
\end{equation}
Because the local unweighted mass matrix on \(\hK\) is symmetric positive definite, \(\mathcal G_h\) is well defined and linear, and \eqref{eq:semidiscrete-gradient} is equivalent to \(q_h=\mathcal G_h\bX_h\). Using the common edge parameter \(s\), define the symmetric positive semidefinite jump bilinear form
\begin{equation}\label{eq:jump-form}
 J_h(\bm u,\bm v)
 =\sum_{e\in\mathcal E_h}\gamma_e\int_0^1
  \Jump{\bm u}_K\cdot\Jump{\bm v}_K\,\dd s,
\end{equation}
which is independent of edge orientation because swapping \(K\) and \(E\) flips both jumps simultaneously. The edge-measure rescaling \eqref{eq:penalty-compatibility}--\eqref{eq:paired-flux} yields the following adjointness identity.

\begin{lemma}[Discrete adjointness]\label{lem:discrete-adjoint}
For all \(\bX_h,\bm v\in W_h^k\) and \(p_h\in\Sigma_h^k\), the numerical fluxes \eqref{eq:numerical-fluxes} and discrete gradient \eqref{eq:discrete-gradient} satisfy
\begin{equation}\label{eq:discrete-adjoint}
 -(p_h,\Dhat\bm v)_h
 +\sum_{K\in\mathcal T_h}\int_{\partial\hK}\widehat{p_h\bm\nu_K}\cdot\bm v_K\,\dd\widehat s_K
 =-(p_h,\mathcal G_h\bm v)_h-J_h(\bX_h,\bm v).
\end{equation}
\end{lemma}
\begin{proof}
Integrating \eqref{eq:discrete-gradient} by parts on each \(K\) and setting \(\vartheta=p_h\) gives
\[
 (p_h,\mathcal G_h\bm v)_K-(p_h,\Dhat\bm v)_K
 =\int_{\partial\hK}(\Avg{\bm v}-\bm v_K)\cdot(p_{h,K}\bm\nu_K)\,\dd\widehat s_K.
\]
On each edge \(e=\overline K\cap\overline E\), we have \(\Avg{\bm v}-\bm v_K=\tfrac12\Jump{\bm v}_K\) and \(\Avg{\bm v}-\bm v_E=-\tfrac12\Jump{\bm v}_K\). Changing variables to the common parameter \(s\) via \(\dd\widehat s_K=\ell_{e,K}\,\dd s\) and \(\dd\widehat s_E=\ell_{e,E}\,\dd s\), and summing over all \(K\in\mathcal T_h\), yields
\[
 (p_h,\mathcal G_h\bm v)_h-(p_h,\Dhat\bm v)_h
 =\sum_{e\in\mathcal E_h}\int_0^1 F_e(p_h)\cdot\Jump{\bm v}_K\,\dd s,
\]
where the integrand is invariant under exchanging \(K\) and \(E\). On the other hand, invoking the conservativity relation \eqref{eq:paired-flux} in the boundary flux sum gives
\[
 \begin{aligned}
 \sum_{K\in\mathcal T_h}\int_{\partial\hK}\widehat{p_h\bm\nu_K}\cdot\bm v_K\,\dd\widehat s_K
 &=\sum_{e\in\mathcal E_h}\int_0^1\ell_{e,K}\widehat{p_h\bm\nu_K}\cdot(\bm v_K-\bm v_E)\,\dd s\\
 &=-\sum_{e\in\mathcal E_h}\int_0^1\bigl(F_e(p_h)+\gamma_e\Jump{\bX_h}_K\bigr)\cdot\Jump{\bm v}_K\,\dd s,
 \end{aligned}
\]
since \(\bm v_K-\bm v_E=-\Jump{\bm v}_K\). Combining the two identities cancels the central flux \(F_e(p_h)\) identically and establishes \eqref{eq:discrete-adjoint}.
\end{proof}

Summing \eqref{eq:semidiscrete-curvature} over all \(K\in\mathcal T_h\) and applying Lemma~\ref{lem:discrete-adjoint} gives the compact global curvature equation
\begin{equation}\label{eq:global-curvature}
 (H_h\bn_h^\star,\bm v)_h
 =(p_h,\mathcal G_h\bm v)_h+J_h(\bX_h,\bm v),
 \qquad \forall\,\bm v\in W_h^k.
\end{equation}
We therefore define the modified discrete surface energy
\begin{equation}\label{eq:semidiscrete-energy}
 E_h(\bX_h)
 =\sum_{K\in\mathcal T_h}\int_{\hK}g(\mathcal G_h\bX_h)\,\dd\hx
  +\tfrac12 J_h(\bX_h,\bX_h),
\end{equation}
and abbreviate \(E_h(t)=E_h(\bX_h(t))\). Whenever neighboring position traces agree across every edge, the lifting term in \eqref{eq:discrete-gradient} vanishes, giving \(\mathcal G_h\bX_h=\Dhat\bX_h\) and \(J_h(\bX_h,\bX_h)=0\), so \(E_h(\bX_h)\) reduces to the geometric patch area \(S\) in \eqref{eq:geometric-area}. Once trace jumps develop, however, \(\mathcal G_h\bX_h\) generally differs from \(\Dhat\bX_h\), and edges carrying nonzero jumps with \(\gamma_e>0\) contribute positive penalty terms to \(E_h\).

\begin{theorem}[Semidiscrete energy law]\label{thm:semidiscrete-energy}
Let \(\bX_h\in C^1(I;W_h^k)\) be the position component of a solution of \eqref{eq:semidiscrete-scheme} on an interval \(I\). If \(q_h=\mathcal G_h\bX_h\) has rank two on every closed element \(K\) throughout \(I\), then
\begin{equation}\label{eq:semidiscrete-energy-law}
 \frac{\dd}{\dd t}E_h(t)+\sum_{K\in\mathcal T_h}\int_{\hK}H_h^2 w_h\,\dd\hx=0.
\end{equation}
\end{theorem}
\begin{proof}
Because the reference mesh and averaging operator are independent of time, \(\mathcal G_h\) commutes with time differentiation, giving \((q_h)_t=\mathcal G_h(\bX_h)_t\). Since \(q_h\) has rank two throughout the compact triangle \(\hK\), \(g(q_h)\) is strictly positive and smooth, allowing differentiation under the integral sign. Applying the chain rule to \(g(q_h)\), testing \eqref{eq:semidiscrete-metric} with \(\Theta=(q_h)_t\), and setting \(\bm v=(\bX_h)_t\) in \eqref{eq:global-curvature}, we obtain
\[
 \begin{aligned}
 \frac{\dd}{\dd t}E_h
 &=(Dg(q_h),(q_h)_t)_h+J_h(\bX_h,(\bX_h)_t)\\
 &=(p_h,(q_h)_t)_h+J_h(\bX_h,(\bX_h)_t)
  =(H_h\bn_h^\star,(\bX_h)_t)_h.
 \end{aligned}
\]
Taking \(\phi=H_h\) in \eqref{eq:semidiscrete-normal} and summing over \(K\in\mathcal T_h\) yields \eqref{eq:semidiscrete-energy-law}.
\end{proof}

\begin{remark}\label{rem:two-measures}
In \eqref{eq:semidiscrete-energy-law}, the squared curvature is integrated against the geometric area measure \(w_h\,\dd\hx=|\bn_h^\star|\,\dd\hx\) induced by \(\Dhat\bX_h\), whereas the area contribution to \(E_h\) uses the auxiliary-gradient measure \(g(q_h)\,\dd\hx\). Both measures therefore enter the exact dissipation identity whenever neighboring traces separate.
\end{remark}

\section{Time discretization and analysis}\label{sec:fully-discrete}
We construct a linear one-step update by freezing the geometric normal, geometric area density, and auxiliary metric coefficient at the preceding time level. The algebraic analysis below is independent of existence for the initialized semidiscrete system.

For a time step \(\tau>0\), set \(t_j=j\tau\) (\(j=0,1,\ldots\)). Given \(\bX_h^m\in W_h^k\) and \(q_h^m=\mathcal G_h\bX_h^m\in\Sigma_h^k\)---initialized by \(\bX_h^0=I_h^k\bX^0\) from \eqref{eq:initial-position-interpolation}, for which matching traces yield \(q_h^0=\Dhat\bX_h^0\)---define
\[
 \bn_m^\star=(\bX_h^m)_{\widehat{x}_1}\times(\bX_h^m)_{\widehat{x}_2},\qquad
 w_m=|\bn_m^\star|,\qquad
 G_m=G(q_h^m),\qquad
 A_m=g(q_h^m)G_m^{-1}.
\]
We assume the admissibility condition
\begin{equation}\label{eq:coefficient-assumption}
 \operatorname{rank} q_h^m=2\ \text{a.e.\ on each element},\qquad
 A_m\in L^1(\hK)^{2\times2}\ \text{on each element},
\end{equation}
under which \(A_m\) is symmetric positive definite almost everywhere and all polynomial moments appearing below are finite.

Writing \(\delta\bX^m=\bX_h^{m+1}-\bX_h^m\), the linearly implicit backward Euler scheme seeks \((\bX_h^{m+1},H_h^{m+1},p_h^{m+1},q_h^{m+1})\in W_h^k\times V_h^k\times\Sigma_h^k\times\Sigma_h^k\) such that
\begin{subequations}\label{eq:fully-discrete-scheme}
\begin{align}
 (\bn_m^\star\cdot\delta\bX^m,\phi)_h+\tau(w_m H_h^{m+1},\phi)_h&=0,\label{eq:fully-discrete-normal}\\
 (H_h^{m+1}\bn_m^\star,\bm v)_h
   &=(p_h^{m+1},\mathcal G_h\bm v)_h+J_h(\bX_h^{m+1},\bm v),\label{eq:fully-discrete-curvature}\\
 (p_h^{m+1},\Theta)_h&=(q_h^{m+1}A_m,\Theta)_h,\label{eq:fully-discrete-metric}\\
 q_h^{m+1}&=\mathcal G_h\bX_h^{m+1},\label{eq:fully-discrete-gradient}
\end{align}
\end{subequations}
for all \((\phi,\bm v,\Theta)\in V_h^k\times W_h^k\times\Sigma_h^k\). By Lemma~\ref{lem:discrete-adjoint}, \eqref{eq:fully-discrete-curvature} is equivalent to the elementwise numerical-flux equation evaluated with the new unknowns and old geometric coefficients, while \eqref{eq:fully-discrete-metric} determines \(p_h^{m+1}\) via polynomial moments and an exact unweighted mass-matrix solve.

\begin{remark}[Compatibility of initial data]\label{rem:initial-compatibility}
The continuous interpolant \eqref{eq:initial-position-interpolation} need not satisfy the algebraic constraints of the semidiscrete system at \(t=0\). Because matching traces imply \(q_h(0)=\mathcal G_h\bX_h^0=\Dhat\bX_h^0\) and \(J_h(\bX_h^0,\bm v)=0\) for all \(\bm v\in W_h^k\), an initial curvature \(H_h(0)\in V_h^k\) would have to satisfy
\[
 (H_h(0)\bn_0^\star,\bm v)_h=(Dg(\Dhat\bX_h^0),\mathcal G_h\bm v)_h,
 \qquad \forall\,\bm v\in W_h^k,
\]
which may have no solution. For example, on a nondegenerate, continuous, piecewise affine surface whose adjacent faces have distinct oriented unit normals, a suitable tangential test function annihilates the left-hand side for every \(H_h(0)\) while leaving the right-hand side nonzero. Thus the semidiscrete energy law is conditional on the existence of a classical solution. By contrast, the fully discrete scheme \eqref{eq:fully-discrete-scheme} requires no \(H_h^0\): at the first step, \(H_h^1\) is determined simultaneously with \(\bX_h^1\) and the auxiliary fields from \(\bX_h^0\) and \(q_h^0=\mathcal G_h\bX_h^0\). Consequently, failure of the semidiscrete constraint at \(t=0\) does not affect the algebraic solvability or uniqueness results of Theorem~\ref{thm:well-posedness}.
\end{remark}

\subsection{Fully discrete energy dissipation}
Set \(E_h^m=E_h(\bX_h^m)\), with \(E_h\) defined in \eqref{eq:semidiscrete-energy}, and write \(\delta q^m=q_h^{m+1}-q_h^m\). Whenever the integrals are finite, denote
\[
 \|r\|_{A_m,h}^2=(rA_m,r)_h,\qquad \|\phi\|_m^2=(w_m\phi,\phi)_h.
\]
Wherever \(G_m\) is invertible, let \(s_1,s_2\ge0\) be the singular values of \(q_h^{m+1}G_m^{-1/2}\in\R^{3\times2}\), and define the nonnegative stretch-dissipation term
\begin{equation}\label{eq:majorization-gap}
 \mathcal D_m=\frac12\sum_{K\in\mathcal T_h}\int_{\hK}g(q_h^m)(s_1-s_2)^2\,\dd\hx.
\end{equation}

\begin{theorem}[Fully discrete energy dissipation]\label{thm:energy-dissipation}
Assume \eqref{eq:coefficient-assumption} and nonnegative penalties \(\gamma_e\ge0\) in \eqref{eq:penalty-compatibility}. For every \(\tau>0\), every solution of \eqref{eq:fully-discrete-scheme} satisfies the exact energy balance
\begin{equation}\label{eq:energy-balance}
 E_h^{m+1}+\tau\|H_h^{m+1}\|_m^2
 +\tfrac12\|\delta q^m\|_{A_m,h}^2
 +\tfrac12 J_h(\delta\bX^m,\delta\bX^m)+\mathcal D_m=E_h^m.
\end{equation}
In particular, \(E_h^{m+1}\le E_h^m\).
\end{theorem}
\begin{proof}
Assumption~\eqref{eq:coefficient-assumption} ensures that \(q_h^{m+1}A_m\in L^1(\hK)^{3\times2}\). Setting \(\Psi_m(r)=\tfrac12(rA_m):r\), direct calculation gives
\[
 \Psi_m(q_h^m)=g(q_h^m),\qquad
 \Psi_m(q_h^{m+1})=\tfrac12 g(q_h^m)(s_1^2+s_2^2),\qquad
 g(q_h^{m+1})=g(q_h^m)s_1s_2,
\]
where the last identity follows from \(\det(G_m^{-1}G(q_h^{m+1}))=s_1^2s_2^2\) and remains valid when \(q_h^{m+1}\) is rank deficient (both sides vanish). Hence
\[
 \Psi_m(q_h^{m+1})-g(q_h^{m+1})=\tfrac12 g(q_h^m)(s_1-s_2)^2\ge0,
\]
whose integrability follows from that of \(\Psi_m(q_h^{m+1})\) and continuity of \(g(q_h^{m+1})\). By the symmetry of \(A_m\),
\[
 \Psi_m(q_h^{m+1})-\Psi_m(q_h^m)
 =(q_h^{m+1}A_m):\delta q^m-\tfrac12(\delta q^m A_m):\delta q^m.
\]
Integrating over \(\hK\), summing over \(K\in\mathcal T_h\), and applying \eqref{eq:fully-discrete-metric} with \(\Theta=\delta q^m\) gives
\[
 \sum_{K\in\mathcal T_h}\int_{\hK}\bigl(g(q_h^{m+1})-g(q_h^m)\bigr)\,\dd\hx
 +\tfrac12\|\delta q^m\|_{A_m,h}^2+\mathcal D_m
 =(p_h^{m+1},\delta q^m)_h.
\]
Since \(\delta q^m=\mathcal G_h\delta\bX^m\), testing \eqref{eq:fully-discrete-normal} with \(\phi=H_h^{m+1}\) and \eqref{eq:fully-discrete-curvature} with \(\bm v=\delta\bX^m\) yields
\[
 (p_h^{m+1},\delta q^m)_h+J_h(\bX_h^{m+1},\delta\bX^m)=-\tau\|H_h^{m+1}\|_m^2.
\]
Combining these relations with the symmetry identity
\[
 2J_h(\bX_h^{m+1},\delta\bX^m)
 =J_h(\bX_h^{m+1},\bX_h^{m+1})-J_h(\bX_h^m,\bX_h^m)+J_h(\delta\bX^m,\delta\bX^m)
\]
proves \eqref{eq:energy-balance}. Nonnegativity of every dissipation term implies \(E_h^{m+1}\le E_h^m\).
\end{proof}

\begin{remark}\label{rem:nondegeneracy}
The spectrum of \(A_m\) clarifies both assumption \eqref{eq:coefficient-assumption} and its conditioning implications. If \(\alpha\ge\beta>0\) are the singular values of \(q_h^m\), then \(g(q_h^m)=\alpha\beta\) and \(A_m\) has eigenvalues \(\beta/\alpha\) and \(\alpha/\beta\). Thus \(A_m\) is invariant under isotropic rescaling of \(q_h^m\), whereas severe local anisotropy (\(\alpha\gg\beta\)) drives its condition number \((\alpha/\beta)^2\) up. For instance, \(q=(\bm e_1,\xi\bm e_2)\) has rank two almost everywhere on \(\hK\), yet \(g(q)G(q)^{-1}=\operatorname{diag}(\xi,\xi^{-1})\) fails to be integrable near \(\xi=0\). Under \eqref{eq:coefficient-assumption}, \(p_h^{m+1}\) remains well defined via polynomial moments even if \(q_h^{m+1}A_m\notin L^2(\hK)^{3\times2}\). Finally, Theorem~\ref{thm:energy-dissipation} guarantees monotonicity for each admissible step; advancing further requires verifying \eqref{eq:coefficient-assumption} for \(q_h^{m+1}\).
\end{remark}

\subsection{Solvability and uniqueness criteria}
Introduce the bilinear forms
\[
 \begin{aligned}
  a_m(\phi,\chi)&=(w_m\phi,\chi)_h,\qquad
  b_m(\bm v,\phi)=(\bn_m^\star\cdot\bm v,\phi)_h,\\
  c_m(\bm u,\bm v)&=((\mathcal G_h\bm u)A_m,\mathcal G_h\bm v)_h+J_h(\bm u,\bm v).
 \end{aligned}
\]
Eliminating \(q_h^{m+1}\) and \(p_h^{m+1}\) reduces \eqref{eq:fully-discrete-scheme} to the equivalent saddle-point system
\begin{equation}\label{eq:weak-solvability-system}
 \begin{aligned}
  c_m(\bX_h^{m+1},\bm v)-b_m(\bm v,H_h^{m+1})&=0,\\
  -b_m(\bX_h^{m+1},\phi)-\tau a_m(H_h^{m+1},\phi)&=-b_m(\bX_h^m,\phi).
 \end{aligned}
\end{equation}
The following elementary lemma isolates the algebraic solvability mechanism.

\begin{lemma}[Symmetric semidefinite saddle system]\label{lem:algebraic-solvability}
Let \(C\) and \(M\) be finite symmetric positive semidefinite matrices, let \(B\) be any matrix of compatible size, and let \(c>0\). Then
\[
 \mathbb K=\begin{pmatrix}C&-B^T\\-B&-cM\end{pmatrix}
 \quad\text{satisfies}\quad
 \ker\mathbb K=(\ker C\cap\ker B)\times(\ker M\cap\ker B^T).
\]
Moreover, for every vector \(\bm b\), the system \(\mathbb K\binom{\bm x}{\bm u}=\binom{\bm 0}{-B\bm b}\) is solvable.
\end{lemma}
\begin{proof}
If \(\binom{\bm z}{\bm\eta}\in\ker\mathbb K\), multiplying the two block equations by \(\bm z^T\) and \(\bm\eta^T\) and subtracting gives \(\bm z^TC\bm z+c\bm\eta^TM\bm\eta=0\). Positive semidefiniteness forces \(C\bm z=0\) and \(M\bm\eta=0\), and the original equations then give \(B^T\bm\eta=0\) and \(B\bm z=0\). The converse follows by direct substitution, establishing the kernel formula. Every kernel vector is orthogonal to the right-hand side since \(\bm\eta^TB\bm b=(B^T\bm\eta)^T\bm b=0\), and symmetry in finite dimensions gives \(\operatorname{range}\mathbb K=(\ker\mathbb K)^\perp\), proving solvability.
\end{proof}

Define the subspaces
\begin{equation}\label{eq:undetermined-space}
 \begin{aligned}
  \mathcal Z_m&=\{\bm z\in W_h^k:\mathcal G_h\bm z=0,\ J_h(\bm z,\bm z)=0,\ b_m(\bm z,\phi)=0\ \forall\,\phi\in V_h^k\},\\
  \mathcal N_m&=\{\eta\in V_h^k:a_m(\eta,\eta)=0\}.
 \end{aligned}
\end{equation}

\begin{theorem}[One-step existence and uniqueness]\label{thm:well-posedness}
Under \eqref{eq:coefficient-assumption}, the scheme \eqref{eq:fully-discrete-scheme} admits a solution for every \(\tau>0\). The auxiliary fields \(q_h^{m+1}\) and \(p_h^{m+1}\) are unique, while \(\bX_h^{m+1}\) and \(H_h^{m+1}\) are unique modulo \(\mathcal Z_m\) and \(\mathcal N_m\), respectively. Thus \(\bX_h^{m+1}\) is unique if and only if \(\mathcal Z_m=\{\bm0\}\), and \(H_h^{m+1}\) is unique if and only if \(w_m\not\equiv0\) on every element.
\end{theorem}
\begin{proof}
In any fixed polynomial bases, let \(C,M,B\) represent \(c_m,a_m,b_m\), with \(B\) mapping position coefficients to scalar test moments. Both \(C\) and \(M\) are symmetric positive semidefinite, and almost-everywhere positive definiteness of \(A_m\) gives
\[
 \ker C=\{\bm z:\mathcal G_h\bm z=0,\ J_h(\bm z,\bm z)=0\},
\]
identifying functions with their coefficient vectors. Any \(\eta\in\mathcal N_m\) satisfies \(w_m\eta=0\) almost everywhere; since \(|\bn_m^\star|=w_m\), it follows that \(\eta\bn_m^\star=\bm0\) almost everywhere and hence \(\ker M\subseteq\ker B^T\). Lemma~\ref{lem:algebraic-solvability} therefore proves existence and identifies the mixed kernel as \(\mathcal Z_m\times\mathcal N_m\).

For any fixed position \(\bX_h^{m+1}\), the exact unweighted mass matrices uniquely determine \(q_h^{m+1}\) and \(p_h^{m+1}\). Since differences of solutions in \(\bX_h^{m+1}\) lie in \(\mathcal Z_m\) and have vanishing discrete gradients, both auxiliary fields are invariant under the entire mixed kernel.

It remains to characterize the uniqueness of the curvature. On each element, \(w_m\) is continuous and nonnegative. If \(w_m\not\equiv0\), then \(w_m>0\) on a nonempty open subset of \(\hK\), so any polynomial \(\eta\) satisfying \(\int_{\hK}w_m\eta^2\,\dd\hx=0\) vanishes on that open set and hence identically, giving \(\mathcal N_m=\{0\}\). Conversely, if \(w_m\equiv0\) on some element \(K\), then every curvature polynomial supported on \(K\) belongs to \(\mathcal N_m\), so \(\mathcal N_m\) is nontrivial.
\end{proof}

\begin{remark}[Selection of a representative]\label{rem:singular-gauge}
When the kernel is nontrivial, the exact unweighted orthogonality conditions
\[
 (\bX_h^{m+1}-\bX_h^m,\bm z)_h=0\quad(\bm z\in\mathcal Z_m),\qquad
 (H_h^{m+1},\eta)_h=0\quad(\eta\in\mathcal N_m)
\]
single out a unique representative without altering the auxiliary fields or any term in the energy balance \eqref{eq:energy-balance}, because \(\mathcal G_h\bm z=0\), \(J_h(\bm z,\bm v)=0\), and \(w_m\eta=0\) for these kernel functions.
\end{remark}

\begin{corollary}[Positive penalties and normal moments]\label{cor:normal-moments}
Assume \eqref{eq:coefficient-assumption} and suppose \(\gamma_e>0\) on every edge \(e\in\mathcal E_h\). Then \eqref{eq:fully-discrete-scheme} admits a unique solution if and only if \(w_m\not\equiv0\) on every element and, on each connected component \(\mathcal C\subset\mathcal T_h\),
\begin{equation}\label{eq:normal-nondegeneracy}
 \bigl\{\bm c\in\R^3:b_m(\bm c,\phi)=0\text{ for every }\phi\in V_h^k\text{ supported on }\mathcal C\bigr\}=\{\bm0\}.
\end{equation}
If \(\mathcal T_h\) is connected, the test functions range over all of \(V_h^k\).
\end{corollary}
\begin{proof}
By Theorem~\ref{thm:well-posedness}, it suffices to show that \(\mathcal Z_m=\{\bm0\}\) is equivalent to \eqref{eq:normal-nondegeneracy}. Let \(\bm z\in\mathcal Z_m\). Since \(J_h(\bm z,\bm z)=\sum_{e\in\mathcal E_h}\gamma_e\int_0^1|\Jump{\bm z}_K|^2\,\dd s=0\) with \(\gamma_e>0\) on every edge, every polynomial jump vanishes identically along its edge, so \(\Avg{\bm z}=\bm z_K\) on \(\partial\hK\). Integrating \eqref{eq:discrete-gradient} by parts yields
\[
 (\mathcal G_h\bm z,\vartheta)_K=(\Dhat\bm z,\vartheta)_K,
 \qquad \forall\,\vartheta\in[\Pk{k}(\hK)]^{3\times2}.
\]
Because \(\mathcal G_h\bm z=0\) and \(\Dhat\bm z\in[\Pk{k-1}(\hK)]^{3\times2}\subset[\Pk{k}(\hK)]^{3\times2}\), choosing \(\vartheta=\Dhat\bm z\) gives \(\Dhat\bm z=0\) on every element, so \(\bm z\) is elementwise constant. Edge connectivity and matching traces force \(\bm z\) to be constant on each connected component \(\mathcal C\). Conversely, any componentwise constant field satisfies \(\mathcal G_h\bm z=0\) and \(J_h(\bm z,\bm z)=0\), so it lies in \(\mathcal Z_m\) precisely when \(b_m(\bm z,\phi)=0\) for all \(\phi\in V_h^k\). Since test functions may be supported on individual components, \(\mathcal Z_m=\{\bm0\}\) is equivalent to \eqref{eq:normal-nondegeneracy} holding on every \(\mathcal C\).
\end{proof}

For \(k=1\), \(\bn_m^\star\) is constant on each triangle, so \eqref{eq:normal-nondegeneracy} reduces to \(\operatorname{span}\{\bn_m^\star|_K:K\in\mathcal C\}=\R^3\) on each component \(\mathcal C\) (equivalently, the unit element normals span \(\R^3\) on nondegenerate triangles). For arbitrary degree \(k\ge1\), let \(\{\phi_i\}_{i=1}^{n_k}\) be a basis of \(\Pk{k}(\hK)\) (extended by zero outside each element) and form the \(3\times3\) symmetric matrix
\[
 \bm d_{K,i}=\int_{\hK}\bn_m^\star\phi_i\,\dd\hx\in\R^3,\qquad
 M_{\mathcal C}=\sum_{K\in\mathcal C}\sum_{i=1}^{n_k}\bm d_{K,i}\bm d_{K,i}^T.
\]
Since \(\bm c^TM_{\mathcal C}\bm c=\sum_{K\in\mathcal C}\sum_{i=1}^{n_k}(\bm c\cdot\bm d_{K,i})^2\) for all \(\bm c\in\R^3\), condition \eqref{eq:normal-nondegeneracy} holds on \(\mathcal C\) if and only if \(M_{\mathcal C}\) is positive definite---a criterion independent of the chosen basis.

\begin{corollary}[Geometric sufficient condition]\label{cor:closed-surface-normals}
Let \(k\ge1\) and \(\bX_h^m\in W_h^k\). Suppose that on a connected component \(\mathcal C\) of \(\mathcal T_h\), \(\bX_h^m\) has matching traces and gives an outward-oriented, multiplicity-one parametrization of the boundary \(\partial\Omega_m\) of a bounded Lipschitz domain \(\Omega_m\subset\R^3\). If \(|\Omega_m|>0\), then \eqref{eq:normal-nondegeneracy} holds on \(\mathcal C\).
\end{corollary}
\begin{proof}
Suppose \(\bm c\in\R^3\) satisfies \(b_m(\bm c,\phi)=0\) for all \(\phi\in V_h^k\) supported on \(\mathcal C\). Taking \(\phi=\bm c\cdot\bX_h^m\) on \(\mathcal C\) and \(\phi=0\) elsewhere gives an admissible test function in \(V_h^k\). By the orientation and multiplicity assumptions, changing variables to \(\partial\Omega_m\) (with outward unit normal \(\bn\)) and applying the divergence theorem to \(\bm F(\bm x)=(\bm c\cdot\bm x)\bm c\) (which satisfies \(\operatorname{div}\bm F=|\bm c|^2\)) yield
\[
 0=b_m(\bm c,\phi)
 =\sum_{K\in\mathcal C}\int_{\hK}(\bm c\cdot\bn_m^\star)(\bm c\cdot\bX_h^m)\,\dd\hx
 =\int_{\partial\Omega_m}(\bm c\cdot\bn)(\bm c\cdot\bm x)\,\dd S
 =|\bm c|^2|\Omega_m|.
\]
Since \(|\Omega_m|>0\), it follows that \(\bm c=\bm0\).
\end{proof}

\subsection{Schur-complement reduction and quadrature preservation}
Fix elementwise polynomial bases for \(V_h^k\) and \(W_h^k\), and let \(M\), \(B\), and \(C\) represent \(a_m\), \(b_m\), and \(c_m\), respectively, ordered so that \(b_m(\bm v_h,\phi_h)=\bm\phi^TB\bm v\) (where \(\bm v\) and \(\bm\phi\) are the coefficient vectors of \(\bm v_h\) and \(\phi_h\)). Write \(\bm x^m\) for the coefficient vector of \(\bX_h^m\), set \(\delta\bm x^m=\bm x^{m+1}-\bm x^m\), and denote the coefficient vector of \(H_h^{m+1}\) by \(\bm u^{m+1}\).

\begin{proposition}[Schur-complement reduction and positive definiteness]\label{prop:schur-complement}
Assume \eqref{eq:coefficient-assumption} and that \(w_m\not\equiv0\) on every element \(K\in\mathcal T_h\). Then \(M\) is block diagonal with symmetric positive definite \(n_k\times n_k\) blocks, while \(B\) is block diagonal with \(n_k\times3n_k\) blocks. The mixed system \eqref{eq:weak-solvability-system} is equivalent to
\begin{equation}\label{eq:position-solve}
 C_\tau\delta\bm x^m=-C\bm x^m,\qquad
 C_\tau=C+\tau^{-1}B^TM^{-1}B,\qquad
 \bm u^{m+1}=-\tau^{-1}M^{-1}B\delta\bm x^m.
\end{equation}
The matrix \(C_\tau\) is symmetric positive semidefinite, with
\[
 \ker C_\tau=\ker C\cap\ker B,\qquad -C\bm x^m\in\operatorname{range}C_\tau.
\]
Under the identification of functions with coefficient vectors, \(\ker C_\tau\) equals \(\mathcal Z_m\). Hence \(C_\tau\) is positive definite if and only if the position update is unique; in particular, if \(\gamma_e>0\) on every edge, positive definiteness is equivalent to \eqref{eq:normal-nondegeneracy} on every connected component.
\end{proposition}
\begin{proof}
Because \(a_m\) and \(b_m\) involve no inter-element coupling, \(M\) and \(B\) have the stated block-diagonal structures. As in the proof of Theorem~\ref{thm:well-posedness}, \(w_m\not\equiv0\) on each element implies that every \(n_k\times n_k\) block of \(M\) is symmetric positive definite. In matrix form, \eqref{eq:weak-solvability-system} reads
\[
 C(\bm x^m+\delta\bm x^m)-B^T\bm u^{m+1}=0,\qquad
 B\delta\bm x^m+\tau M\bm u^{m+1}=0.
\]
Eliminating \(\bm u^{m+1}\) from the second equation and substituting into the first gives \eqref{eq:position-solve}. For any vector \(\bm v\) representing \(\bm v_h\in W_h^k\),
\[
 \bm v^TC_\tau\bm v
 =\|\mathcal G_h\bm v_h\|_{A_m,h}^2+J_h(\bm v_h,\bm v_h)
  +\tau^{-1}(B\bm v)^TM^{-1}(B\bm v)\ge0.
\]
Each term is nonnegative, so \(\bm v\in\ker C_\tau\) if and only if \(\mathcal G_h\bm v_h=0\), \(J_h(\bm v_h,\bm v_h)=0\), and \(B\bm v=0\), i.e., \(\ker C_\tau=\ker C\cap\ker B\), which corresponds to \(\mathcal Z_m\). Moreover, every \(\bm v\in\ker C_\tau\) satisfies \(\bm v^T(-C\bm x^m)=-(C\bm v)^T\bm x^m=0\), so symmetry gives \(-C\bm x^m\in\operatorname{range}C_\tau\). The positive-definiteness characterizations follow directly from Theorem~\ref{thm:well-posedness} and Corollary~\ref{cor:normal-moments}.
\end{proof}

Because \(M\) and \(B\) are strictly block diagonal, the Schur term \(\tau^{-1}B^TM^{-1}B\) introduces no inter-element fill-in and can be assembled via one local factorization of the \(n_k\times n_k\) curvature mass matrix per element (with \(n_k=3,6,10\) for \(k=1,2,3\)), followed by local solves with multiple right-hand sides. Since \(\mathcal G_h\) couples each element only to itself and its edge-sharing neighbors, \(C\) has at most a distance-two stencil on the dual mesh graph. Whenever \(\mathcal Z_m=\{\bm0\}\), \eqref{eq:position-solve} can be solved by sparse Cholesky factorization or preconditioned conjugate gradients; otherwise, a gauge such as Remark~\ref{rem:singular-gauge} selects a unique increment.

In practice, all integrals in \eqref{eq:fully-discrete-scheme} are evaluated by Gaussian quadrature. The following proposition gives exact sufficient conditions preserving both the discrete energy balance and the Schur-complement reduction.

\begin{proposition}[Quadrature-evaluated energy balance and solvability]\label{prop:quadrature-balance}
Suppose that \(\hK\) and \([0,1]\) are equipped with positive-weight quadrature rules exact for polynomials of total degree at most \(2k\), with edge nodes and weights matched in the common parameter \(s\). Assume further that \(G_m\) is invertible at every volume quadrature node on every element, and that all metric, normal, and area-density integrals in \eqref{eq:fully-discrete-scheme} and \(E_h\) are evaluated by these rules. Then:
\begin{enumerate}
\item the discrete adjointness identity \eqref{eq:discrete-adjoint}, the fully discrete energy balance \eqref{eq:energy-balance}, and the solvability and kernel characterization of Theorem~\ref{thm:well-posedness} hold verbatim for the quadrature-evaluated forms;
\item if \(w_m>0\) on a \(\Pk{k}(\hK)\)-unisolvent subset of volume quadrature nodes on each element (in particular, if \(w_m>0\) at every volume node), then the quadrature-weighted curvature mass matrix \(M\) is symmetric positive definite on every element, and the Schur-complement reduction \eqref{eq:position-solve} remains valid.
\end{enumerate}
\end{proposition}
\begin{proof}
Unweighted mass products have degree at most \(2k\), volume derivative products have degree at most \(2k-1\), and edge products have degree at most \(2k\); hence the quadrature rules reproduce \eqref{eq:discrete-gradient}, \eqref{eq:jump-form}, and \eqref{eq:discrete-adjoint} exactly. Invertibility of \(G_m(\hx_\ell)\) makes \(A_m(\hx_\ell)\) symmetric positive definite at every volume node \(\hx_\ell\). Since all weights \(\varpi_\ell\) are positive, \(\sum_\ell\varpi_\ell(r(\hx_\ell)A_m(\hx_\ell)):r(\hx_\ell)=0\) for \(r\in[\Pk{k}(\hK)]^{3\times2}\) forces \(r(\hx_\ell)=0\) at every node, and degree-\(2k\) exactness then gives \(\int_{\hK}|r|_F^2\,\dd\hx=\sum_\ell\varpi_\ell|r(\hx_\ell)|_F^2=0\), so \(r\equiv0\). Likewise, vanishing of the quadrature-weighted seminorm of \(\eta\in V_h^k\) forces \(w_m(\hx_\ell)\eta(\hx_\ell)=0\), and thus \(\eta(\hx_\ell)\bn_m^\star(\hx_\ell)=\bm0\), at every volume node. The pointwise identities in the proof of Theorem~\ref{thm:energy-dissipation} and the kernel argument of Theorem~\ref{thm:well-posedness} therefore carry over nodewise, proving~(1).

For~(2), if \(\phi\in\Pk{k}(\hK)\) satisfies \(\sum_\ell\varpi_\ell w_m(\hx_\ell)\phi(\hx_\ell)^2=0\), then \(\phi(\hx_\ell)=0\) at every node with \(w_m(\hx_\ell)>0\). If those nodes contain a \(\Pk{k}(\hK)\)-unisolvent subset, then \(\phi\equiv0\), proving positive definiteness of each local curvature mass block. In particular, if \(w_m>0\) at every volume node, degree-\(2k\) exactness gives \(\int_{\hK}\phi^2\,\dd\hx=0\) and hence \(\phi\equiv0\). Elementwise inversion of \(M\) then yields \eqref{eq:position-solve}.
\end{proof}

\section{Numerical experiments}\label{sec:experiments}
We denote the degree-\(k\) parametric LDG scheme \eqref{eq:fully-discrete-scheme} by LDG-\(\Pk{k}\) and implement each step via the Schur-complement formulation \eqref{eq:position-solve} using Gaussian quadrature rules satisfying Proposition~\ref{prop:quadrature-balance}.

For each physical patch \(\sigma_K(t)\), write \(|\sigma_K(t)|=\int_{\hK}w_h\,\dd\hx\) for its geometric area. In all experiments we choose the time-independent, scale-invariant penalty weights
\[
 \gamma_e=S(0)/\min_K|\sigma_K(0)|,\qquad \omega_{e,K}=\gamma_e/\ell_{e,K}.
\]
Along each trajectory, we monitor the normalized modified energy, normalized jump penalty, and relative energy--area discrepancy:
\[
 \frac{E_h(t)}{E_h(0)},\qquad
 \frac{E_p(t)}{E_h(0)},\qquad
 \frac{|E_h(t)-S(t)|}{S(t)},\qquad
 E_p(t)=\tfrac12 J_h(\bX_h,\bX_h).
\]
Matching initial traces imply \(E_h(0)=S(0)\). While \(E_p\) tracks global trace separation and \(|E_h-S|/S\) measures the departure of the modified energy from geometric patch area, small values of these global quantities do not rule out localized trace separation or severe mesh distortion near a developing singularity.

To quantify mesh quality, write \(\Dhat\bX_{h,K}=[\bm u\ \bm v]\) and \(w_h=|\bm u\times\bm v|\). Let \(B=\bigl(\begin{smallmatrix}1&1/2\\0&\sqrt{3}/2\end{smallmatrix}\bigr)\) map \(\hK\) onto a unit equilateral triangle, and let \(s_1\ge s_2\) be the singular values of \(J_K=[\bm u\ \bm v]B^{-1}\). Wherever \(w_h>0\), the local distortion indicator is
\[
 d_K(\hx)=\frac{|\bm u|^2+|\bm v|^2+|\bm u-\bm v|^2}{2\sqrt{3}\,w_h}
 =\frac12\left(\frac{s_1}{s_2}+\frac{s_2}{s_1}\right)\ge1.
\]
For affine maps, \(w_h=2|\sigma_K|\) and \(d_K=(a_K^2+b_K^2+c_K^2)/(4\sqrt{3}|\sigma_K|)\), where \(a_K,b_K,c_K\) are the side lengths. Taking extrema over all elements and all points of \(\hK\), we define
\[
 \mathcal R_h^J=U_hD_h,\qquad
 U_h=\frac{w_{\max}}{w_{\min}},\qquad
 D_h=\max_{K,\hx}d_K(\hx)
\]
when \(w_{\min}>0\), and \(\mathcal R_h^J=+\infty\) otherwise. Both factors are scale invariant, attaining \(U_h=D_h=1\) if and only if all \(\bX_{h,K}\circ B^{-1}\) are affine similarities of equal scale. In particular, \(\mathcal R_h^J<\infty\) if and only if \(\Dhat\bX_{h,K}\) has rank two everywhere on \(\hK\) for every \(K\in\mathcal T_h\).

In all surface visualizations below, individual snapshots are rescaled to fit their panels, whereas all reported areas and diagnostics are computed on the original, unscaled numerical surfaces. Throughout this section, the \emph{last saved time} denotes the time of the final retained snapshot before visible shape loss or severe mesh distortion, and therefore depends on the time step and output/visual criterion.

\subsection{Shrinking sphere}
Under MCF, the unit sphere shrinks with radius \(R(t)=\sqrt{1-4t}\) and area \(S_{\mathrm{ex}}(t)=4\pi(1-4t)\), vanishing at the extinction time \(T_\ast=1/4\). To evaluate accuracy, we compute the sampled radial error at \(T=0.05\),
\[
 e_{\mathrm{rad}}=\max_{K\in\mathcal T_h}\max_{\hx\in\mathcal Q}\bigl|\,|\bX_{h,K}(\hx,T)|-R(T)\,\bigr|,
\]
over a uniform barycentric sampling grid \(\mathcal Q\subset\hK\), measuring the distance from sampled patch points to the exact sphere.

Table~\ref{tab:sphere-convergence} reports the mesh-generator input size \(h_{\mathrm{in}}\), the maximum initial physical edge length \(h_{\mathrm{eff}}\), the triangle count \(N\), and the sampled radial errors for \(k=1,2,3\) under simultaneous space--time refinement with nominal step \(\tau_0=0.05h_{\mathrm{eff}}^{k+1}\). Convergence rates are computed as \(\log(e_j/e_{j+1})/\log(h_j/h_{j+1})\) with \(e_j=e_{\mathrm{rad},j}\) and \(h_j=h_{\mathrm{eff},j}\), confirming the expected rates of approximately \(k+1\) for LDG-\(\Pk{k}\).

\begin{table}[htbp!]
\centering
\caption{Sampled radial errors at \(T=0.05\) for the shrinking sphere under simultaneous mesh and time-step refinement, with nominal step \(\tau_0=0.05h_{\mathrm{eff}}^{k+1}\).}
\label{tab:sphere-convergence}
\begin{tabular*}{\linewidth}{@{\extracolsep{\fill}}rrr cc cc cc@{}}
\toprule
&&&\multicolumn{2}{c}{LDG-\(\Pk{1}\)}&\multicolumn{2}{c}{LDG-\(\Pk{2}\)}&
   \multicolumn{2}{c}{LDG-\(\Pk{3}\)}\\
\cmidrule(lr){4-5}\cmidrule(lr){6-7}\cmidrule(lr){8-9}
\(h_{\mathrm{in}}\)&\(h_{\mathrm{eff}}\)&\(N\)&Error&Rate&Error&Rate&Error&Rate\\
\midrule
1.2&1.0515&20&\(2.08{\times}10^{-1}\)&--&\(4.61{\times}10^{-2}\)&--&\(2.06{\times}10^{-2}\)&--\\
0.8&0.6180&80&\(6.28{\times}10^{-2}\)&2.25&\(5.28{\times}10^{-3}\)&4.08&\(3.05{\times}10^{-3}\)&3.59\\
0.4&0.3249&320&\(1.66{\times}10^{-2}\)&2.07&\(7.10{\times}10^{-4}\)&3.12&\(2.28{\times}10^{-4}\)&4.03\\
0.2&0.1646&1280&\(4.21{\times}10^{-3}\)&2.02&\(8.79{\times}10^{-5}\)&3.07&\(1.40{\times}10^{-5}\)&4.10\\
\bottomrule
\end{tabular*}
\end{table}

\begin{figure}[!htbp]
\centering
\resizebox{0.8836\linewidth}{!}{\input{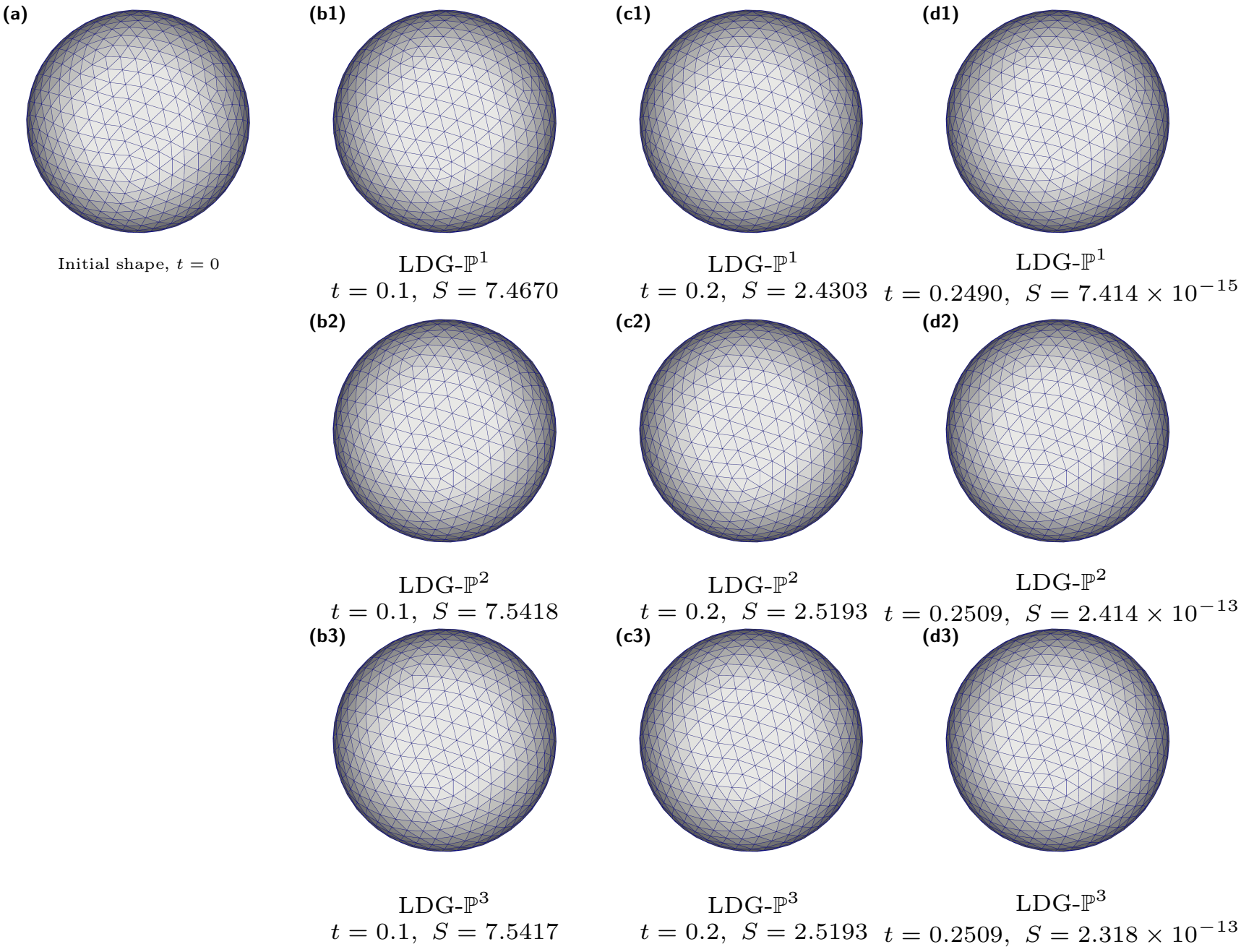}\unskip}
\caption{Shrinking sphere with \(N=1280\) and \(\tau=10^{-4}\). Panel (a) shows the initial sphere, and the three rows correspond to LDG-\(\Pk{1}\), LDG-\(\Pk{2}\), and LDG-\(\Pk{3}\) with indicated times and geometric areas. Snapshots are independently rescaled. The final snapshots for \(k=2,3\) lie slightly past the exact extinction time \(T_\ast=0.25\).}
\label{fig:p123-unit-sphere-evolution}
\end{figure}

\begin{figure}[!htbp]
\centering
\compactdiagnosticrows{0.44}{0.475}{%
  \resizebox{0.8272\linewidth}{!}{\input{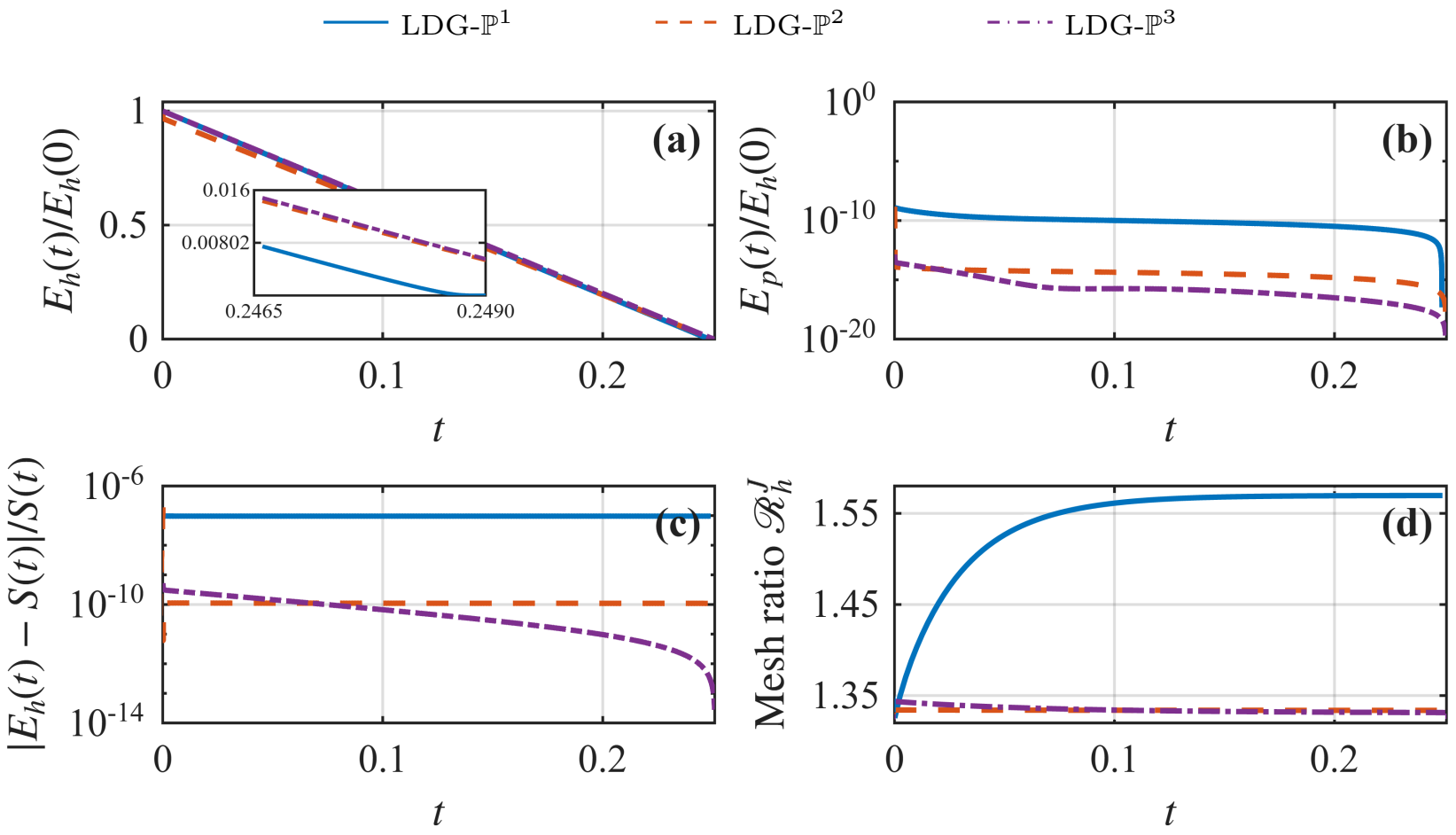}\unskip}}
\caption{Shrinking-sphere diagnostics for \(N=1280\) and \(\tau=10^{-4}\). Panels (a)--(d) show \(E_h/E_h(0)\), \(E_p/E_h(0)\), \(|E_h-S|/S\), and \(\mathcal R_h^J\), respectively. The final times are \(0.2490\) for LDG-\(\Pk{1}\) and \(0.2509\) for LDG-\(\Pk{2}\) and LDG-\(\Pk{3}\).}
\label{fig:unit-sphere-p12-diagnostics}
\end{figure}

Figure~\ref{fig:p123-unit-sphere-evolution} displays the evolution for \(N=1280\) and \(\tau=10^{-4}\). All three schemes preserve an approximately spherical profile as the surface contracts. At \(t=0.2\), the exact area is \(0.8\pi\approx2.51327\): LDG-\(\Pk{1}\) yields \(S=2.4303\) (about \(3.3\%\) below the exact value), whereas both LDG-\(\Pk{2}\) and LDG-\(\Pk{3}\) yield \(S=2.5193\) to the displayed precision (about \(0.24\%\) above it). For all three degrees, the modified energy decreases monotonically across the reported interval, while both the normalized jump penalty and the relative energy--area discrepancy remain small (Figure~\ref{fig:unit-sphere-p12-diagnostics}).

\begin{figure}[!htbp]
\centering
\includegraphics[width=0.846\linewidth]{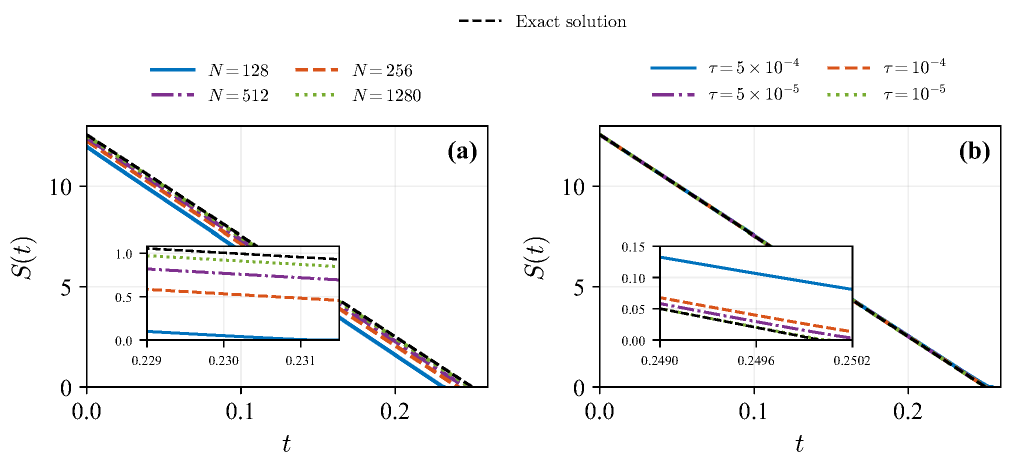}
\vspace{-4mm}
\caption{Geometric patch area \(S(t)\) compared against the exact sphere area (black dashed). Panel (a) varies \(N\) for LDG-\(\Pk{1}\) with \(\tau=10^{-4}\), and panel (b) varies \(\tau\) for LDG-\(\Pk{2}\) with \(N=256\). Insets enlarge the behavior near the collapse of the coarsest run.}
\label{fig:sphere-area-supplement}
\end{figure}

Figure~\ref{fig:sphere-area-supplement} and Table~\ref{tab:sphere-supplement-endpoints} isolate the effects of spatial and temporal refinement separately. For LDG-\(\Pk{1}\) at fixed \(\tau=10^{-4}\), coarser meshes underestimate the surface area and reach their last saved times earlier, approaching \(T_\ast\) from below as \(N\) increases. Conversely, for LDG-\(\Pk{2}\) at fixed \(N=256\), reducing \(\tau\) moves the last saved time toward \(T_\ast\) from above. This temporal delay follows directly from applying \eqref{eq:fully-discrete-scheme} to an exact concentric sphere of radius \(R_m\), which gives
\[
 R_{m+1}=\frac{R_m}{1+2\tau/R_m^2},\qquad
 R_m^2-R_{m+1}^2=4\tau\frac{1+\tau/R_m^2}{(1+2\tau/R_m^2)^2}<4\tau.
\]
Whereas the exact sphere loses area \(16\pi\tau\) per step prior to extinction, this implicit recurrence contracts more slowly and maintains \(R_m>0\) at every finite step. For \(\tau=10^{-4}\), it yields \(4\pi R_{2000}^2\approx2.51933\) at \(t=0.2\), matching the LDG-\(\Pk{2}\) and LDG-\(\Pk{3}\) areas reported above.

\begin{table}[!htbp]
\centering
\caption{Last saved times before visible shape loss or severe mesh distortion for the shrinking sphere. Left: mesh refinement for LDG-\(\Pk{1}\) with \(\tau=10^{-4}\). Right: time-step refinement for LDG-\(\Pk{2}\) with \(N=256\).}
\label{tab:sphere-supplement-endpoints}
\begin{tabular}{rr@{\qquad\qquad}rr}
\toprule
\multicolumn{2}{c}{LDG-\(\Pk{1}\), \(\tau=10^{-4}\)}&
\multicolumn{2}{c}{LDG-\(\Pk{2}\), \(N=256\)}\\
\cmidrule(lr){1-2}\cmidrule(lr){3-4}
\(N\)&Last time&\(\tau\)&Last time\\
\midrule
128&0.23150&\(5\times10^{-4}\)&0.25400\\
256&0.24120&\(10^{-4}\)&0.25090\\
512&0.24590&\(5\times10^{-5}\)&0.25045\\
1280&0.24900&\(10^{-5}\)&0.25007\\
\bottomrule
\end{tabular}
\end{table}

\subsection{Dumbbell-shaped surfaces}
We examine two dumbbell benchmarks from \cite{JiangSuZhang2024} together with an axially stretched long-neck variant. Their initial surfaces are parametrized by
\[
 \begin{aligned}
  \bX(\theta,\varphi;0)&=
  \bigl(c\cos\varphi,\,
  (a\cos^2\varphi+b)\cos\theta\sin\varphi,\,
  (a\cos^2\varphi+b)\sin\theta\sin\varphi\bigr)^T,\\
  &\qquad (\theta,\varphi)\in[0,2\pi)\times[0,\pi],
 \end{aligned}
\]
with \((a,b,c)=(0.6,0.4,1)\), \((0.7,0.3,1)\), and \((0.7,0.3,1.5)\) for the fat, thin, and long-neck dumbbells, respectively. All runs use \(\tau=10^{-4}\).

For comparison, we include the conforming linear BGN-PFEM scheme, denoted BGN-FE-\(\Pk{1}\) \cite{BarrettGarckeNurnberg2008,JiangSuZhang2024}, which applies continuous piecewise affine elements in space and semi-implicit Euler stepping in time to the weak form of \eqref{eq:mcf-model}, solving a coupled linear system assembled on the current surface at each step. Within each test, all compared methods share the same reference triangulation \(\mathcal T_h\), with initial positions interpolated at their respective polynomial degrees.

\paragraph{Fat dumbbell}
\begin{figure}[!htbp]
\centering
\resizebox{0.846\linewidth}{!}{\input{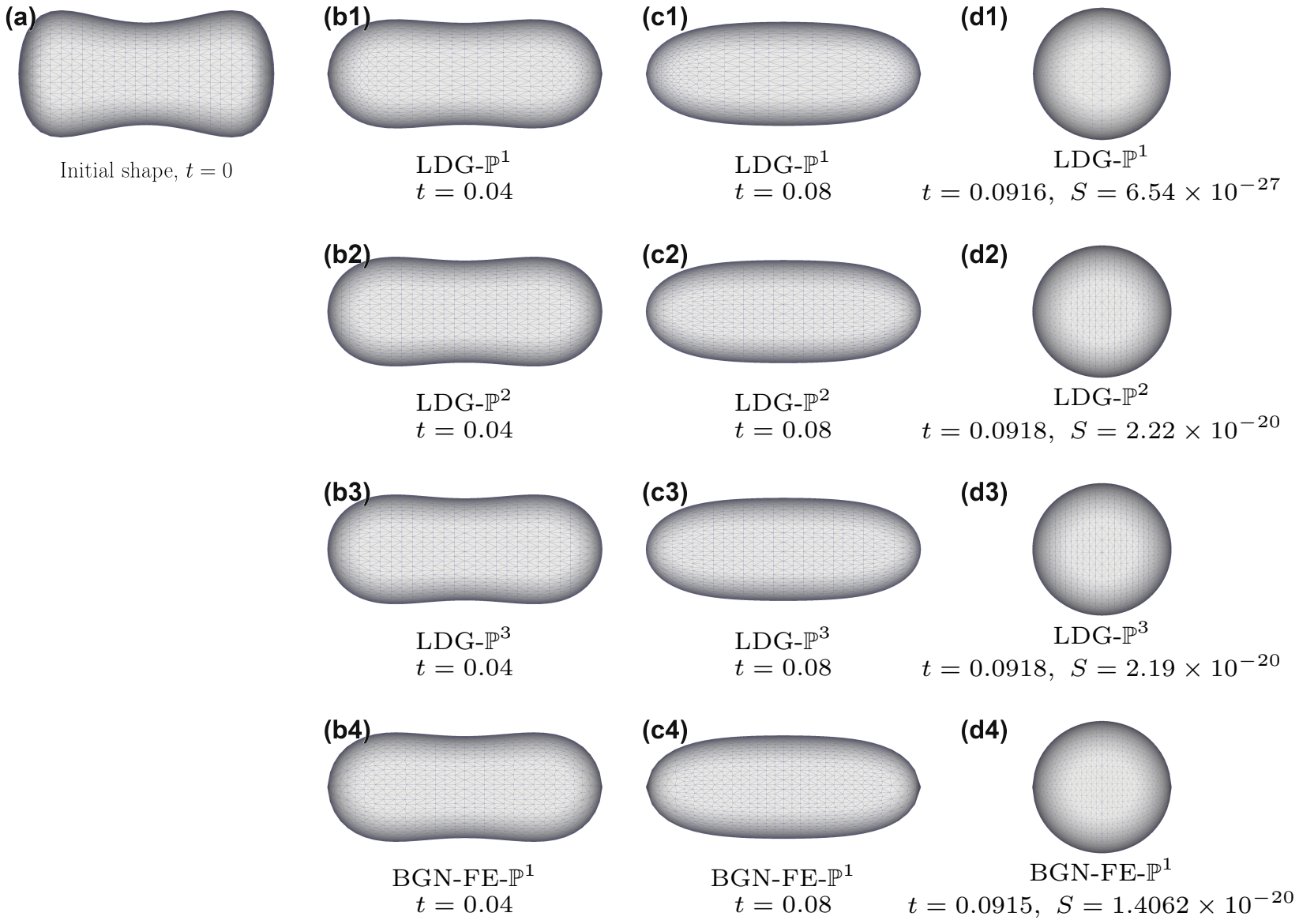}\unskip}
\vspace{-3mm}\caption{Fat dumbbell with \(N=3604\) and \(\tau=10^{-4}\). Panel (a) shows the initial surface, and the four rows display LDG-\(\Pk{1}\), LDG-\(\Pk{2}\), LDG-\(\Pk{3}\), and BGN-FE-\(\Pk{1}\). The rightmost column shows the last saved states with their times and geometric areas. Snapshots are independently rescaled.}
\label{fig:fat-dumbbell-p1-p2}
\end{figure}

\begin{figure}[!htbp]
\centering
\compactdiagnosticrows{0.44}{0.475}{\resizebox{0.846\linewidth}{!}{\input{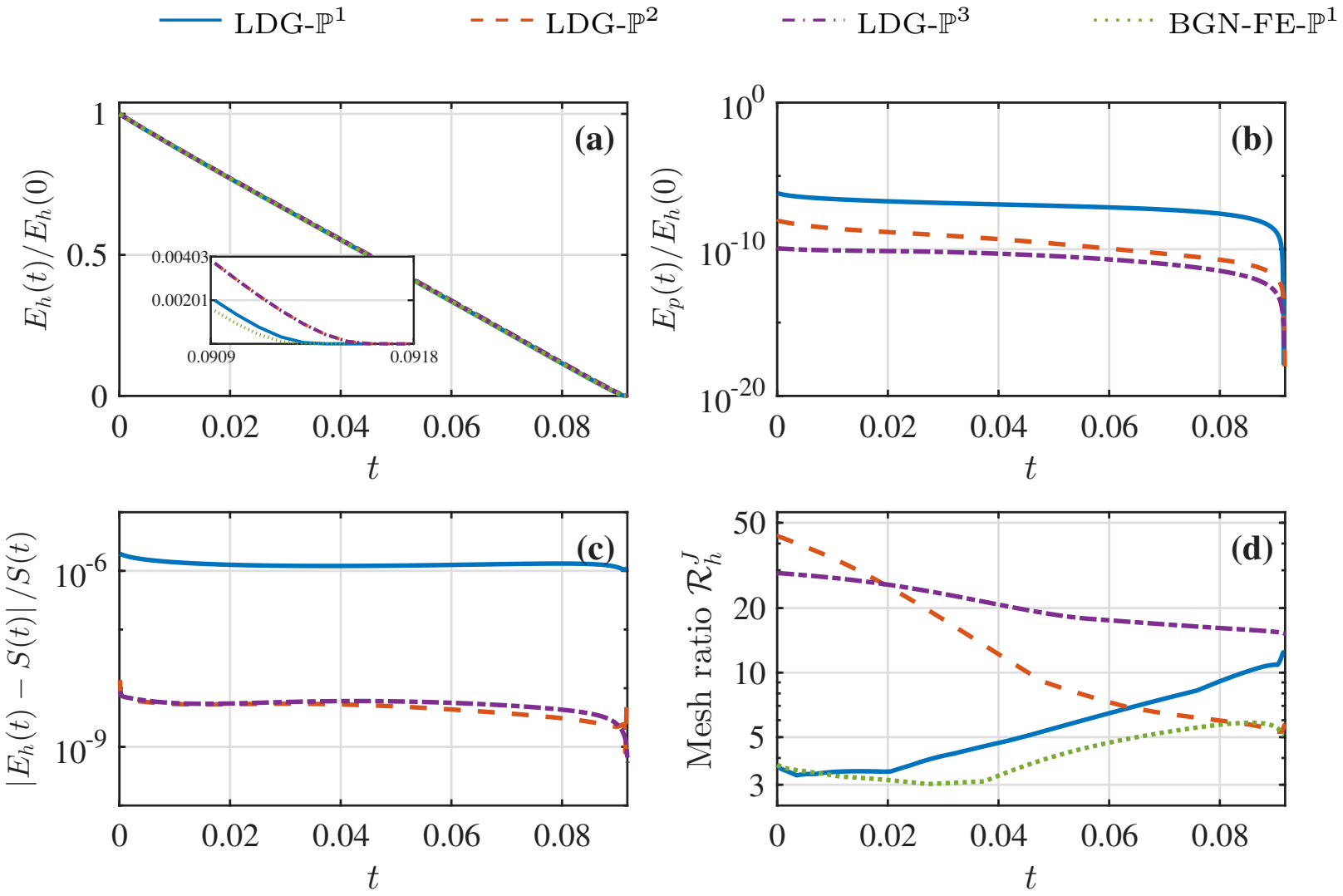}\unskip}}
\vspace{-3mm}\caption{Fat-dumbbell diagnostics. Panel (a) shows the normalized LDG energies \(E_h/E_h(0)\) and the normalized BGN area \(S/S(0)\). Panels (b) and (c) display \(E_p/E_h(0)\) and \(|E_h-S|/S\) for the three LDG methods, and panel (d) compares \(\mathcal R_h^J\) across all four methods.}
\label{fig:fat-dumbbell-p1-diagnostics}
\end{figure}

Figure~\ref{fig:fat-dumbbell-p1-p2} shows the evolution on \(N=3604\) triangles: the waist smooths out and the surface rounds toward a sphere as it shrinks. The LDG-\(\Pk{2}\) and LDG-\(\Pk{3}\) shapes are visually nearly indistinguishable at the displayed times and yield smaller normalized jump penalties and energy--area discrepancies than LDG-\(\Pk{1}\). Although their mesh ratios \(\mathcal R_h^J\) start slightly higher, they subsequently decline sharply for LDG-\(\Pk{2}\) and steadily for LDG-\(\Pk{3}\) (Figure~\ref{fig:fat-dumbbell-p1-diagnostics}).

\begin{figure}[!htbp]
\centering
\resizebox{0.846\linewidth}{!}{\input{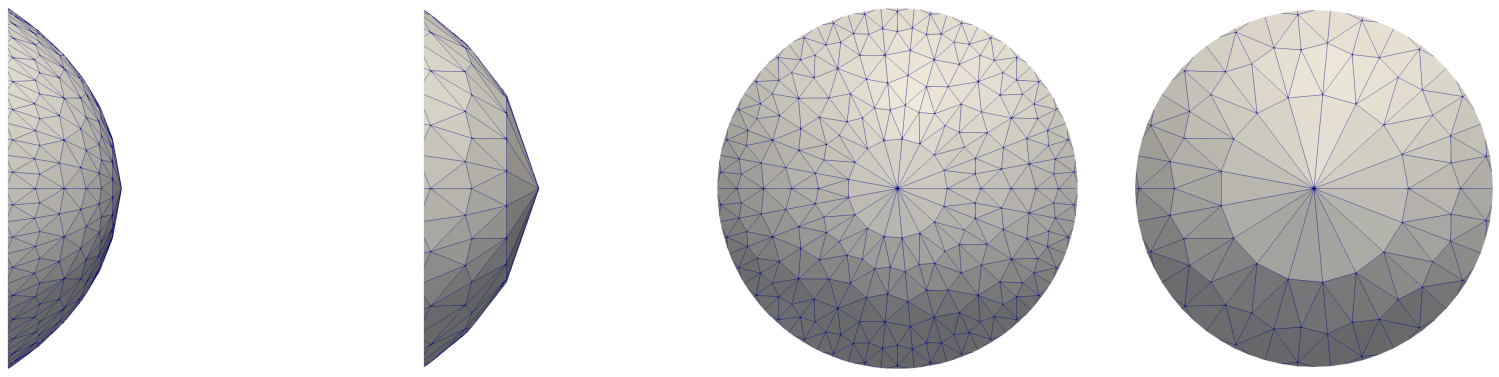}\unskip}
\vspace{-1mm}\caption{Fat-dumbbell caps \(x\ge0.35\) at \(t=0.08\). Panels (a) and (b) show side views, and panels (c) and (d) show axial views, for LDG-\(\Pk{1}\) and BGN-FE-\(\Pk{1}\).}
\label{fig:pole-comparison}
\end{figure}

At \(t=0.08\), the two linear schemes produce distinct triangulations near the poles (Figure~\ref{fig:pole-comparison}, where LDG views are rendered from the saved visualization mesh with merged vertices). Globally, however, neither linear method maintains a uniformly smaller \(\mathcal R_h^J\) over the entire run (Figure~\ref{fig:fat-dumbbell-p1-diagnostics}(d)), showing that local polar snapshots alone do not dictate the ordering of the global distortion measure.

\begin{figure}[!htbp]
\centering
\resizebox{0.846\linewidth}{!}{\input{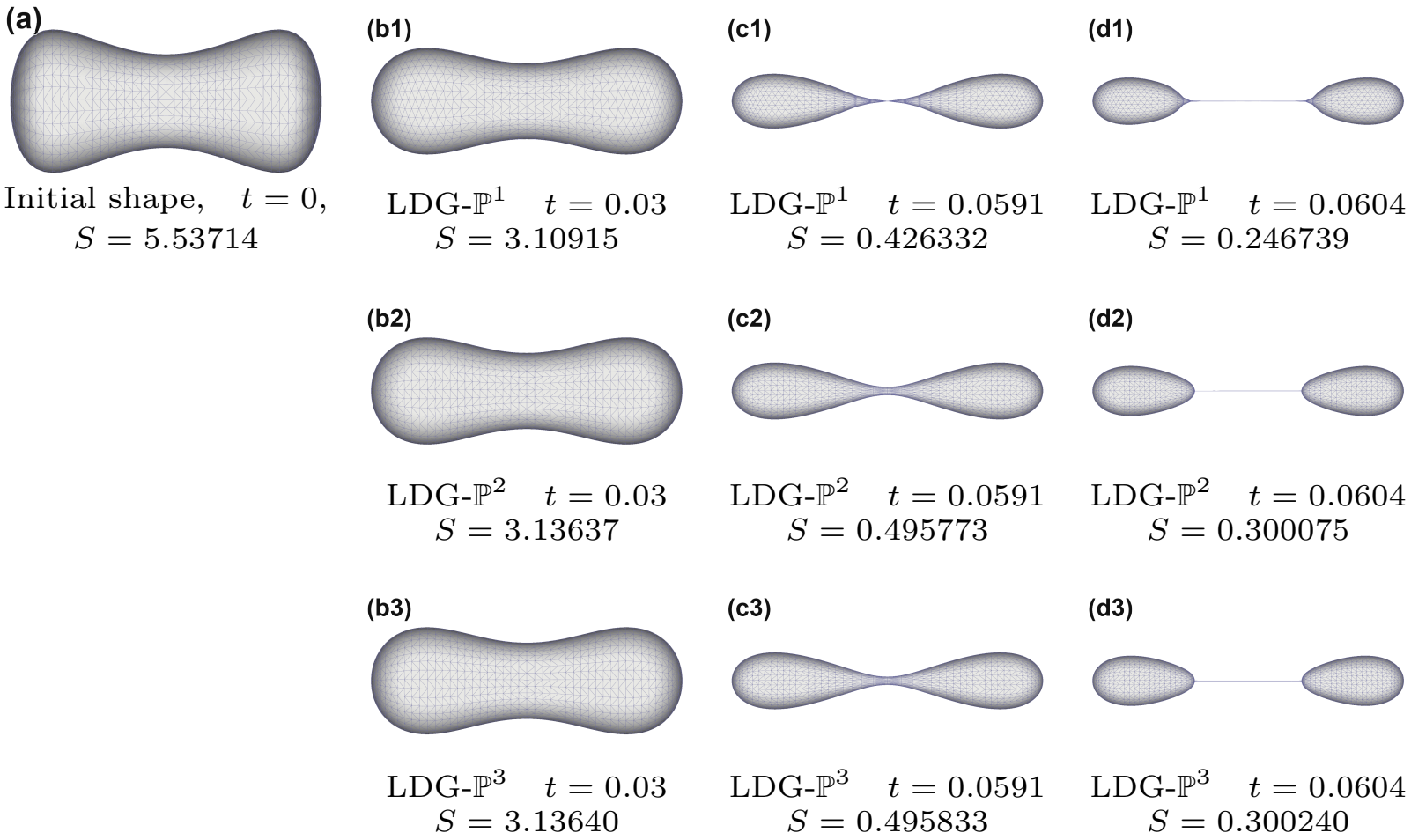}\unskip}
\vspace{-3mm}\caption{Thin-dumbbell evolutions for \(N=3276\) and \(\tau=10^{-4}\). Rows show LDG-\(\Pk{1}\), LDG-\(\Pk{2}\), and LDG-\(\Pk{3}\) at \(t=0,\,0.03,\,0.0591,\,0.0604\).}
\label{fig:thin-dumbbell-p1-p2}
\end{figure}

\paragraph{Thin dumbbell}
Figure~\ref{fig:thin-dumbbell-p1-p2} tracks the evolution on \(N=3276\) triangles. The waist narrows sharply near \(t=0.0591\), the neck-pinch time reported in \cite{JiangSuZhang2024}. At this instant, the geometric areas are \(0.426332\), \(0.495773\), and \(0.495833\) for LDG-\(\Pk{1}\), LDG-\(\Pk{2}\), and LDG-\(\Pk{3}\), respectively; the two higher-degree schemes agree closely, whereas LDG-\(\Pk{1}\) produces a noticeably smaller area.

\begin{figure}[!htbp]
\centering
\compactdiagnosticrows{0.44}{0.475}{%
  \resizebox{0.846\linewidth}{!}{\input{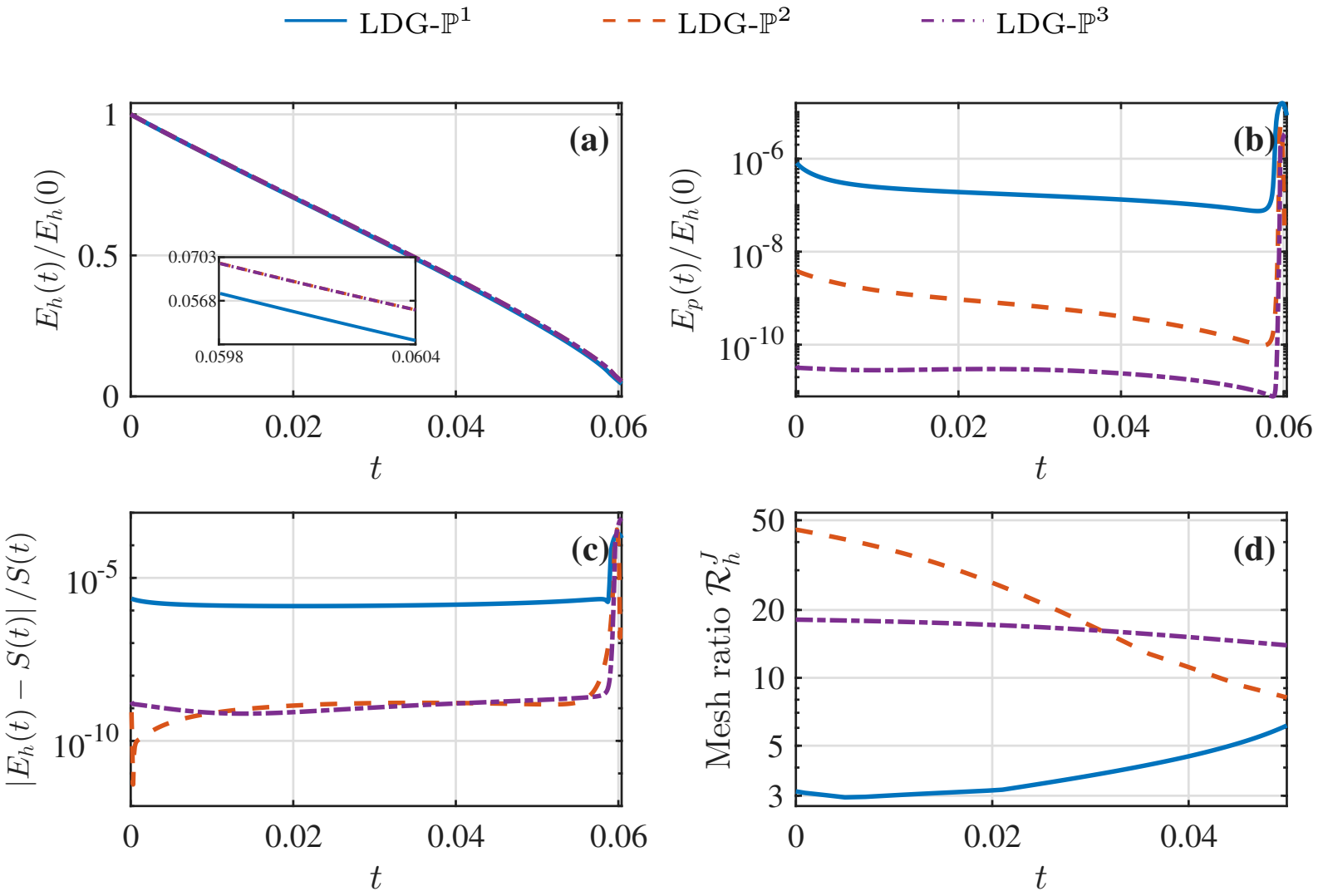}\unskip}}
\vspace{-4mm}\caption{Thin-dumbbell diagnostics. Panels (a)--(d) display \(E_h/E_h(0)\), \(E_p/E_h(0)\), \(|E_h-S|/S\), and \(\mathcal R_h^J\), respectively. Panel (d) terminates at \(t=0.05\), prior to the reference pinch time.}
\label{fig:thin-dumbbell-p1-diagnostics}
\end{figure}

As local patch separation develops near the pinching waist, both \(E_p/E_h(0)\) and \(|E_h-S|/S\) rise sharply (Figure~\ref{fig:thin-dumbbell-p1-diagnostics}). The computations nevertheless continue to \(t=0.0604\) with decreasing modified energy. We note that the energy and solvability theorems apply to steps satisfying the admissibility and quadrature assumptions of Section~\ref{sec:fully-discrete}; the later snapshots record algebraic continuation of the scheme beyond patch separation, and whether they approximate a weak solution of MCF past the singularity remains open.

\paragraph{Long-neck dumbbell}
For the stretched dumbbell (\(N=3276\)), we compare LDG-\(\Pk{1}\) against BGN-FE-\(\Pk{1}\) as well as the linear and quadratic conforming isoparametric finite element methods of \cite{GarckeNurnbergPraetoriusZhang2025}, denoted IFEM-\(\Pk{1}\) and IFEM-\(\Pk{2}\) (implemented with Gaussian quadrature).

\begin{figure}[!htbp]
\centering
\includegraphics[width=0.846\linewidth]{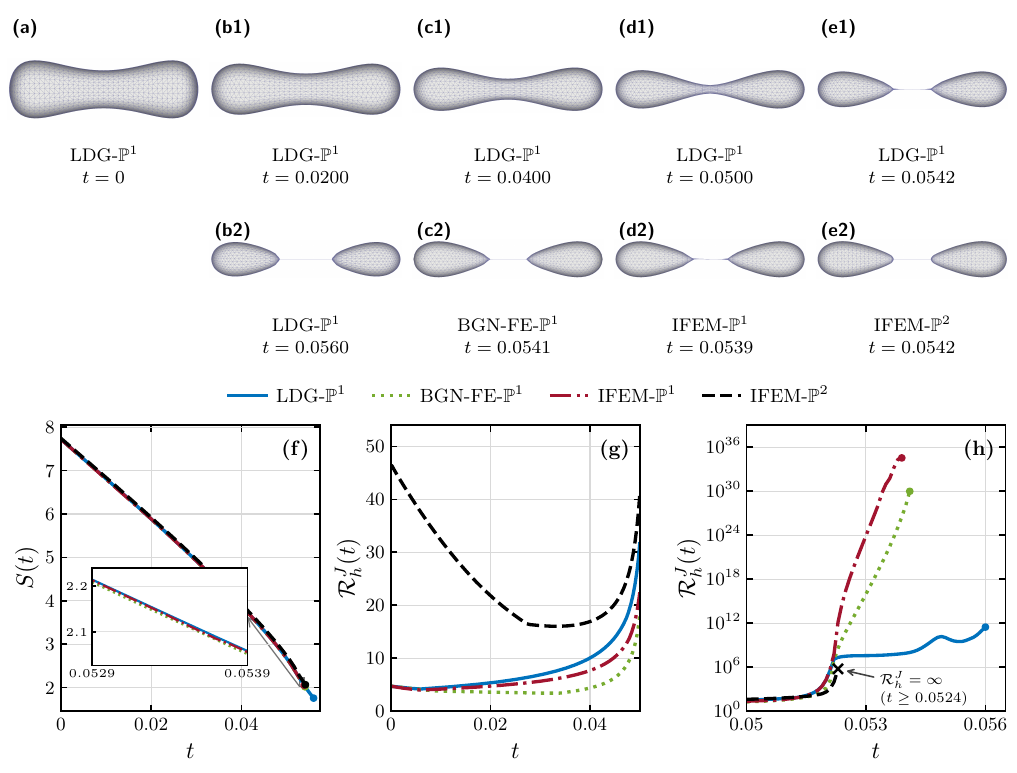}
\vspace{-4mm}\caption{Long-neck dumbbell with \(N=3276\) and \(\tau=10^{-4}\). Panel (a) shows the initial surface; panels (b1)--(e1) show the LDG-\(\Pk{1}\) evolution, and panels (b2)--(e2) display the last shown states of the four methods. Panel (f) compares geometric areas, while panels (g) and (h) show early and late values of \(\mathcal R_h^J\) on linear and logarithmic scales, respectively.}
\label{fig:longneck-comparison}
\end{figure}

The four geometric area histories agree closely over their common time interval (Figure~\ref{fig:longneck-comparison}(f)). Near the end of the simulations, all mesh ratios climb steeply, with LDG-\(\Pk{1}\) maintaining smaller late-time values than the conforming baselines (Figure~\ref{fig:longneck-comparison}(h)).

\subsection{Two tori}
Finally, we consider two tori of major radius \(1\) and minor radii \(r=0.5\) and \(r=0.7\), initialized via
\[
 \bX(\theta,\varphi;0)=
 \bigl((1+r\cos\varphi)\cos\theta,\,
 (1+r\cos\varphi)\sin\theta,\,r\sin\varphi\bigr)^T,
 \qquad (\theta,\varphi)\in[0,2\pi)^2.
\]
Both tests use LDG-\(\Pk{1}\) with \(N=2048\) and \(\tau=10^{-3}\).

\begin{figure}[!htbp]
\centering
\includegraphics[width=0.94\linewidth]{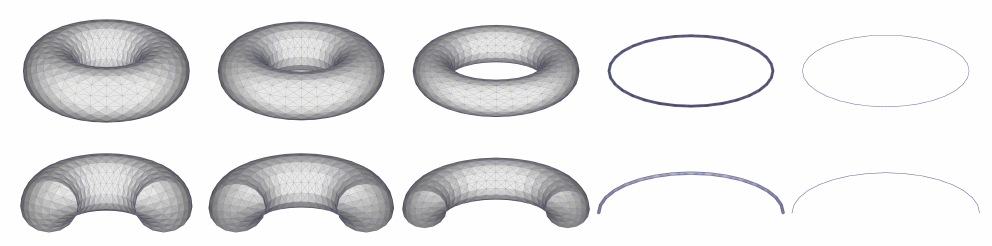}
\vspace{-3mm}\caption{Torus with \(r=0.5\), computed by LDG-\(\Pk{1}\) with \(N=2048\) and \(\tau=10^{-3}\). Exterior (top) and cutaway (bottom) views are shown at \(t=0,\,0.05,\,0.10,\,0.138,\,0.141\) from left to right.}
\label{fig:torus-r05-evolution}
\end{figure}

\begin{figure}[!htbp]
\centering
\compactdiagnosticrows{0.48}{0.53}{%
  \includegraphics[width=0.8836\linewidth]{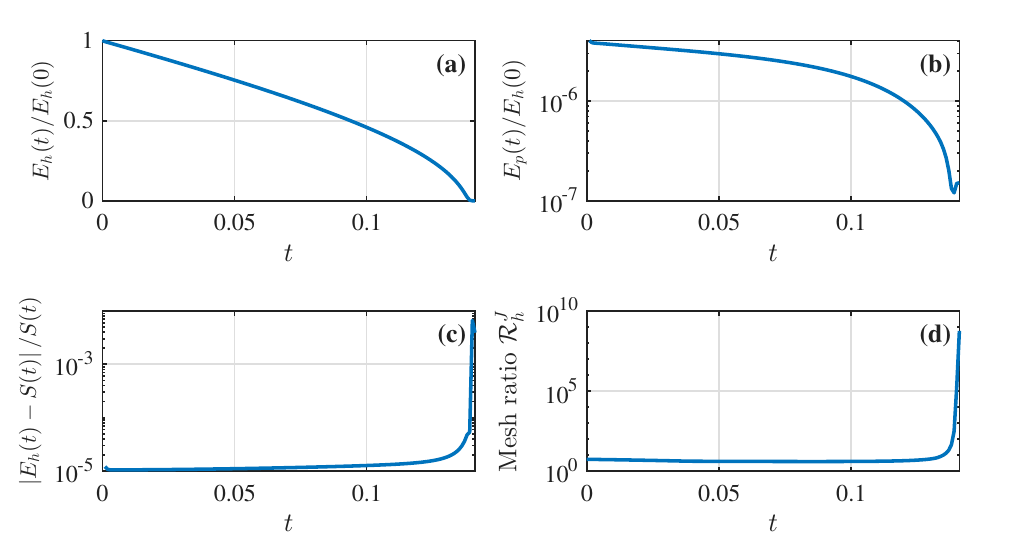}}
\vspace{-3mm}\caption{Diagnostics for the torus with \(r=0.5\). Panels (a)--(d) show \(E_h/E_h(0)\), \(E_p/E_h(0)\), \(|E_h-S|/S\), and \(\mathcal R_h^J\), respectively.}
\label{fig:torus-r05-diagnostics}
\end{figure}

For \(r=0.5\), the tube thins progressively toward a narrow ring (Figure~\ref{fig:torus-r05-evolution}). The modified energy decreases smoothly to a small fraction of its initial value by the last saved time \(t=0.141\), while \(|E_h-S|/S\) stays near \(10^{-5}\) through most of the evolution before rising sharply alongside \(\mathcal R_h^J\) as the mesh deteriorates (Figure~\ref{fig:torus-r05-diagnostics}).

\begin{figure}[!htbp]
\centering
\includegraphics[width=0.9212\linewidth]{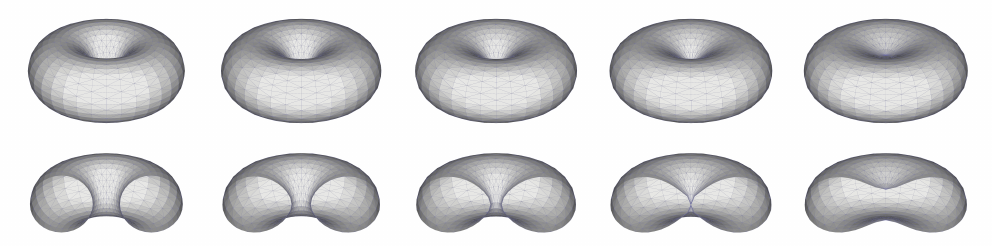}
\vspace{-3mm}\caption{Torus with \(r=0.7\), computed by LDG-\(\Pk{1}\) with \(N=2048\) and \(\tau=10^{-3}\). Exterior (top) and cutaway (bottom) views are shown at \(t=0,\,0.05,\,0.075,\,0.09,\,0.110\) from left to right.}
\label{fig:torus-r07-evolution}
\end{figure}

\begin{figure}[!htbp]
\centering
\compactdiagnosticrows{0.46}{0.505}{%
  \includegraphics[width=0.8836\linewidth]{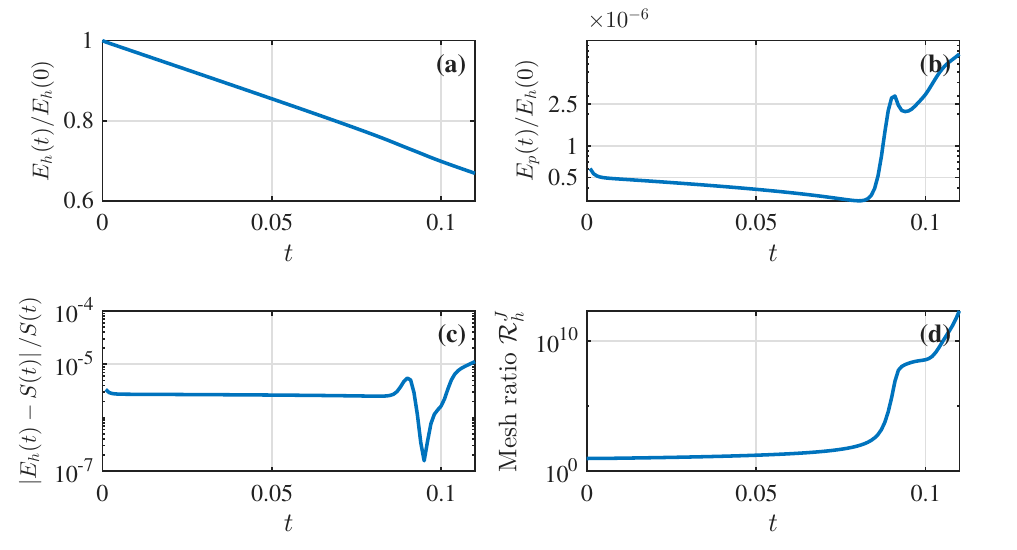}}
\vspace{-3mm}\caption{Diagnostics for the torus with \(r=0.7\). Panels (a)--(d) show \(E_h/E_h(0)\), \(E_p/E_h(0)\), \(|E_h-S|/S\), and \(\mathcal R_h^J\), respectively.}
\label{fig:torus-r07-diagnostics}
\end{figure}

For \(r=0.7\), the central hole closes as the inner rim contracts inward (Figure~\ref{fig:torus-r07-evolution}). At the last saved time \(t=0.110\), the modified energy remains roughly two-thirds of its initial value, and \(|E_h-S|/S\) stays of order \(10^{-5}\) or smaller throughout the reported interval. Nevertheless, the normalized jump penalty climbs near the end of the run and \(\mathcal R_h^J\) grows by more than ten orders of magnitude (Figure~\ref{fig:torus-r07-diagnostics}), demonstrating clearly that a small global energy--area discrepancy can coexist with severe local mesh deterioration.

\section{Conclusions}\label{sec:conclusion}
We have developed and analyzed a parametric LDG method of arbitrary polynomial degree for mean curvature flow of closed surfaces in \(\R^3\). Rescaling the numerical fluxes and jump penalties by the reference edge lengths produces conservative inter-element coupling and a discrete adjointness identity, yielding both a semidiscrete dissipation law and an exact fully discrete energy balance for a modified energy based on the auxiliary gradient and position jumps. From any admissible previous state, the linearly implicit backward Euler update is solvable for every positive time step; we characterized uniqueness explicitly, reduced the system under these conditions to a sparse symmetric positive definite Schur-complement solve, and specified quadrature rules preserving these structural properties.

Numerical tests on a shrinking sphere confirm sampled radial-error convergence rates of approximately \(k+1\) for \(k=1,2,3\) under simultaneous space--time refinement, while dumbbell and torus benchmarks illustrate both the benefits of higher-order patches and the fact that monotone energy decay and small global energy--area discrepancies do not preclude trace separation or severe local mesh deterioration. Promising directions for future work include resolving initial-data compatibility, establishing a priori geometric and temporal error estimates, incorporating tangential mesh control or adaptivity, and extending the framework to anisotropic curvature flows.

\section*{Acknowledgments}
AI-assisted tools were used to assist with language editing and to help check the mathematical derivations and the presentation of the numerical comparisons. The authors reviewed and verified all content and assume full responsibility for the manuscript.

\Needspace{7\baselineskip}

\end{document}